\documentclass[11pt,reqno]{amsart}
\usepackage[a4paper,left=25mm,right=25mm,top=23mm,bottom=24mm,includeheadfoot]{geometry}
\usepackage[T1]{fontenc}
\usepackage{lmodern}
\usepackage{amsmath,amssymb,mathtools,booktabs,array,longtable,graphicx,tikz}
\usepackage[expansion=false]{microtype}
\usepackage[hidelinks]{hyperref}
\numberwithin{equation}{section}
\newtheorem{theorem}{Theorem}[section]
\newtheorem{lemma}[theorem]{Lemma}
\newtheorem{proposition}[theorem]{Proposition}
\newtheorem{corollary}[theorem]{Corollary}
\theoremstyle{remark}
\newtheorem{remark}[theorem]{Remark}
\newcommand{\R}{\mathbb{R}}
\newcommand{\Q}{\mathbb{Q}}
\newcommand{\dd}{\,\mathrm{d}}
\newcommand{\spn}{\operatorname{span}}
\title[Two-energy bounds for the first positive Steklov eigenvalue]{Two-energy lower bounds for the first positive Steklov eigenvalue and a separation criterion for the Gordon--Webb--Wolpert polygons}
\author{Huaian Diao}
\author{Jinrui Zhang}
\AddToHook{cmd/@setauthors/after}{%
  \par\nobreak
  {\centering\normalfont\footnotesize
   School of Mathematics, Jilin University, Changchun 130024, P. R. of China\par}}
\email[Huaian Diao]{diao@jlu.edu.cn}
\email[Jinrui Zhang]{jerryzhang40@gmail.com}
\subjclass[2020]{65N25, 65N30, 65G20, 35P15, 58J50}
\keywords{Steklov eigenvalues, guaranteed eigenvalue bounds,
Crouzeix--Raviart elements, boundary trace, interval arithmetic,
computer-assisted spectral bounds}
\date{}
\begin{document}
\raggedbottom
\begin{abstract}
We derive a lower bound for the first positive pure Steklov
eigenvalue of a polygon from a lower bound for its
Crouzeix--Raviart discretization. The estimate treats the
Dirichlet energies of the edge-average interpolant and its residual
separately. Pairing trace estimates edge by edge and retaining
the angles between boundary edges can sharpen the bound.
For a Dirichlet-isospectral pair of Gordon--Webb--Wolpert polygons
$G_1,G_2$, we establish positive definiteness of the level-five
discrete pencil on $G_1$ at the threshold $53/500$. The two-energy
estimate then gives $\sigma_1(G_1)>0.105955$. Under the stated
identities for the Dirichlet energy and the first two boundary
moments of a quadratic trial function on $G_2$, we obtain
$\sigma_1(G_2)<0.100633<0.105955<\sigma_1(G_1)$.
For the specified discrete thresholds on the three levels examined,
the global two-energy bound first exceeds $0.100633$ at level
three and the scalar bound at level five.
\end{abstract}
\maketitle

\section{Introduction}\label{sec:introduction}
The Steklov spectrum is the spectrum of the Dirichlet-to-Neumann
operator on the boundary of a domain~\cite{GP2017}. Do two polygons
with the same Dirichlet spectrum also have the same Steklov spectrum?
We consider the Gordon--Webb--Wolpert (GWW) pair $G_1,G_2$
specified in~\eqref{eq:domains}. These polygons arise from the
right-isosceles triangular realization in~\cite[Remark~4.9(iv)
and Figure~10]{GWW1992Invent} of the GWW construction~\cite{GWW1992}.
Their Dirichlet spectra coincide by the transplantation in
Appendix~\ref{app:dirichlet}. Numerical computations
in~\cite[Example~4.1]{Nigam2025} suggest that their pure
Steklov spectra differ. We give sufficient conditions for
separation of their first positive eigenvalues when the Steklov
condition is imposed on the entire boundary.

Gordon, Herbrich and Webb constructed isospectral planar sloshing
problems with mixed Steklov--Neumann conditions~\cite{GHW2021}.
For the pure Steklov problem, related results concern strictly
convex analytic plane domains with the same spectrum~\cite{HST2026},
spectral determination of convex polygons~\cite{DGMRV2026}, and an
extremal inequality for the perimeter-normalized first positive
eigenvalue of a polygon~\cite{CZ2026}.

A conforming trial function with nonconstant boundary trace gives
a Rayleigh--Ritz upper bound after subtraction of its boundary
mean. A lower bound requires control of the trace of every
admissible function. The Crouzeix--Raviart (CR) element~\cite{CR1973}
provides a nonconforming approximation for the Steklov
problem~\cite{LLX2013}. Projection-based lower bounds were derived
in~\cite[Theorem~2.4]{YXL2019}. The Steklov application in
Section~3 of that paper includes a reaction term. In the pure
problem considered here the Dirichlet energy vanishes on constants,
so we impose a boundary-mean constraint. Conforming finite element
bounds were developed in~\cite{NLYL2020}. The reduction
in~\cite[Theorem~6.1 and Appendix~A]{CS2026} uses an approximation
quotient and an energy-orthogonal discrete complement. Other
approaches include hybrid high-order methods~\cite{Tran2026},
weak Galerkin Steklov bounds~\cite{LXZ2026}, and a two-stage
higher-order method~\cite{LP2025}.

CR edge-average interpolation gives an orthogonal decomposition
in broken Dirichlet energy. Its residual has zero mean on every
mesh edge, so only the tangential variation of the interpolant
contributes to the boundary cross term. We first pair the trace
and tangential-variation coefficients on each boundary edge.
For triangles with several boundary edges, their relative
directions give a further estimate of the cross term.

Let $\sigma_1(P)$ denote the first positive pure Steklov eigenvalue
of a polygon $P$. On a triangulation
$\mathcal T_h$ of $P$, let $t_h>0$ be a valid lower threshold
for the first positive CR Steklov eigenvalue, $c_h>0$ a bound
for the squared boundary $L^2$-norm of the interpolation residual
relative to its broken Dirichlet energy, and $\beta_h\ge0$ a bound
for the absolute boundary cross term relative to the geometric
mean of the interpolant and residual energies.
Theorem~\ref{thm:transfer} yields
\begin{equation}\label{eq:intro-transfer}
 \sigma_1(P)\ge L_h(\beta_h)
 :=\frac{2}{t_h^{-1}+c_h+
 \sqrt{(t_h^{-1}-c_h)^2+4\beta_h^2}}.
\end{equation}
The geometric coefficient $d_h$ in~\eqref{eq:localconstants}
controls the edgewise tangential variation of the interpolant.
The global cross-term coefficient is $\sqrt{c_hd_h}$.
The locally paired coefficient $\gamma_h$ and the angle-aware
coefficient $\eta_h$ are defined in~\eqref{eq:gamma-local}
and~\eqref{eq:angle-coefficient}, respectively. The inequalities
$0\le\eta_h\le\gamma_h\le\sqrt{c_hd_h}$ in~\eqref{eq:angular-cross}
give the ordering
\[
 L_h(\sqrt{c_hd_h})\le L_h(\gamma_h)\le L_h(\eta_h).
\]
Theorem~\ref{thm:angle-transfer} characterizes strict angular
improvement, and Proposition~\ref{prop:angle-gain} quantifies its gain.
Proposition~\ref{prop:comparison} provides a necessary and
sufficient condition for the lower bound in
\eqref{eq:intro-transfer} to exceed a prescribed target.

The upper bound on $G_2$ uses the Dirichlet energy and the first
two boundary moments of the conforming quadratic trial function
$v_2$ in~\eqref{eq:trial-vector-definition}.
On $G_1$, positive definiteness of the centered CR pencil at a
given threshold $t_h$ gives the discrete inequality needed in
\eqref{eq:intro-transfer}. Suppose the first three moment identities
in~\eqref{eq:trial-data} hold. If the level-three pencil is
positive definite at $t_3=128089/1250000$, the global two-energy
bound gives
$\sigma_1(G_2)<0.100633<0.101\le\sigma_1(G_1)$
(Proposition~\ref{prop:coarse-separation}).
At level five, Section~\ref{subsec:level-five-factorization}
establishes positive definiteness at $t_5=53/500$. The angle-aware
bound therefore gives the separation in Theorem~\ref{thm:main}
under the three moment identities,
\begin{equation}\label{eq:intro-separation}
 \sigma_1(G_2)<\frac{100633}{10^6}
 <\frac{105955}{10^6}<\sigma_1(G_1).
\end{equation}
The level-three and level-five CR quotient spaces have dimensions
$607$ and $9343$, respectively. For the thresholds at levels $2,3,5$,
Table~\ref{tab:task} shows that the scalar bound first exceeds
the target $0.100633$ at level five.
The local and angular refinements raise the lower endpoint at
each of the three levels.

Section~\ref{sec:setting} defines the continuous problem and its CR
discretization. Section~\ref{sec:analysis} proves the transfer
estimates, and Section~\ref{sec:comparison} compares the lower
bounds and gives a separation criterion. Section~\ref{sec:discrete} derives the matrix
inequalities. Section~\ref{sec:numerics} applies the separation
criterion to the GWW pair and compares the bounds on the refined
meshes. The appendices give the trial coefficients, the interval
arithmetic conventions, and the Dirichlet transplantation.

\section{The Steklov problem and its finite element setting}
\label{sec:setting}
Both the continuous problem and its nonconforming approximation use
the full physical boundary. Subtracting the boundary mean removes the
constant eigenmode.

\subsection{Continuous Steklov problem}
Let $P\subset\R^2$ be the
bounded, connected interior of a simple Lipschitz polygon, and set
$\Gamma=\partial P$, with $|\Gamma|>0$.
All spaces and coefficients are real.  For real symmetric matrices,
$\mathsf S\succ0$ and $\mathsf S\succeq0$ mean positive definite and
positive semidefinite; $I_d$ denotes the identity matrix of order $d$.
We use $\dd x$ for planar
Lebesgue measure and $\dd s$ for arclength; $\nu$ is the outward
unit normal, defined almost everywhere on $\Gamma$.
For $u,v\in H^1(P)$ define
\begin{equation}\label{eq:forms}
 \begin{aligned}
 a_P(u,v)&=\int_P\nabla u\cdot\nabla v\dd x,
 &b_P(u,v)&=\int_\Gamma uv\dd s,\\
 V^0(P)&=\left\{u\in H^1(P):\int_\Gamma u\dd s=0\right\}.
 \end{aligned}
\end{equation}
Here and below, boundary values of an $H^1$ function mean its trace.
For a nonzero $u\in H^1(P)$ and $\sigma\in\R$, the problem
\begin{equation}\label{eq:strong-weak}
 -\Delta u=0\quad\text{in }P,\qquad
 \partial_\nu u=\sigma u\quad\text{on }\Gamma
\end{equation}
is understood in the weak sense
\begin{equation}\label{eq:weak}
 a_P(u,v)=\sigma b_P(u,v)\qquad(v\in H^1(P)).
\end{equation}
Testing with $v=1$ gives $\sigma\int_\Gamma u=0$.
If $\sigma=0$, testing with $v=u$ gives $\nabla u=0$;
connectedness makes this kernel exactly the constants.

The first positive eigenvalue has the following variational
characterization~\cite{GP2017}.  On a bounded connected Lipschitz
domain, the trace $H^1(P)\to L^2(\Gamma)$ is bounded and compact,
and the Poincar\'e--Wirtinger inequality holds.  For constants
$C_{\rm tr},C_{\rm PW}>0$ depending only on $P$, and
$u_P=|P|^{-1}\int_Pu\dd x$, these facts give
\begin{equation}\label{eq:trace-coercivity}
 \begin{aligned}
 \|v\|_{L^2(\Gamma)}&\le C_{\rm tr}\|v\|_{H^1(P)}
                       &&(v\in H^1(P)),\\
 \|u-u_P\|_{H^1(P)}&\le C_{\rm PW}\|\nabla u\|_{L^2(P)}
                       &&(u\in V^0(P)),\\
 |\Gamma||u_P|&=\left|\int_\Gamma(u-u_P)\dd s\right|
 \le |\Gamma|^{1/2}C_{\rm tr}C_{\rm PW}\|\nabla u\|_{L^2(P)}.
 \end{aligned}
\end{equation}
Thus, on the closed space $V^0(P)$,
\[
 \|u\|_{H^1(P)}\le C_0\|\nabla u\|_{L^2(P)},\qquad
 C_0=C_{\rm PW}\bigl(1+|P|^{1/2}|\Gamma|^{-1/2}C_{\rm tr}\bigr),
\]
so $a_P$ is an inner product.  A nonconstant affine function,
centered by its boundary mean, has positive boundary norm; hence
the following admissible set is nonempty:
\begin{equation}\label{eq:minmax}
 \sigma_1(P)=\min_{\substack{u\in V^0(P)\\b_P(u,u)>0}}
             \frac{a_P(u,u)}{b_P(u,u)}>0.
\end{equation}
Indeed, normalize a minimizing sequence by $b_P(u_j,u_j)=1$.
The coercivity estimate and compact trace give a subsequence with
\begin{equation}\label{eq:compactness-sequence}
 \begin{aligned}
 u_j&\rightharpoonup u_* &&\text{in }H^1(P),\\
 u_j|_\Gamma&\to u_*|_\Gamma &&\text{in }L^2(\Gamma),\\
 u_*&\in V^0(P),\qquad b_P(u_*,u_*)=1,\\
 a_P(u_*,u_*)&\le\liminf_j a_P(u_j,u_j).
 \end{aligned}
\end{equation}
Thus the infimum is attained.  Moreover,
$b_P(u,u)\le C_{\rm tr}^2C_0^2a_P(u,u)$ proves its positivity.
Differentiation of the quotient at the minimizer yields
\begin{equation}\label{eq:minimizer-euler}
 a_P(u_*,v)=\sigma_1(P)b_P(u_*,v)\qquad(v\in V^0(P)).
\end{equation}
For $v\in H^1(P)$, apply this identity to
$v-|\Gamma|^{-1}\int_\Gamma v\dd s$; both pairings with $u_*$
annihilate the subtracted constant.  Hence~\eqref{eq:weak} holds.
Conversely, testing any positive eigenpair with $1$ and $u$ shows
that $u\in V^0(P)$ and that its eigenvalue is its positive
Rayleigh quotient.  This identifies the minimum in~\eqref{eq:minmax}
as the first positive eigenvalue.

We will also use the boundary variance of an arbitrary trial:
\begin{equation}\label{eq:boundary-variance}
 \begin{aligned}
 \overline v_\Gamma&:=|\Gamma|^{-1}\int_\Gamma v\dd s,\\
 \mathcal V_P(v)&:=b_P(v,v)-|\Gamma|\,\overline v_\Gamma^{\,2}\\
 &=b_P(v-\overline v_\Gamma,v-\overline v_\Gamma)\ge0.
 \end{aligned}
\end{equation}
If $\mathcal V_P(v)>0$, using $v-\overline v_\Gamma$ in
\eqref{eq:minmax} gives $\sigma_1(P)\le a_P(v,v)/\mathcal V_P(v)$.

\subsection{Discrete spaces and edge-average interpolation}
The interpolation used below preserves every edge mean; this will
provide both the energy decomposition and boundary cancellation.
Let $\mathcal T_h$ be a conforming triangulation of $\overline P$
into nondegenerate closed triangles with disjoint interiors and no
hanging nodes. Assume that the triangles are connected through
shared edges.  Write $h_K=\operatorname{diam}(K)$ and
$h=\max_{K\in\mathcal T_h}h_K$.  Denote by $\mathcal E_h$ its set of
edges, by $\mathcal E_{\partial,h}\subset\mathcal E_h$ the physical
boundary edges, and by
$\mathcal E_{\partial}(K)=\{e\subset\partial K:
 e\in\mathcal E_{\partial,h}\}$ the physical edges of $K$.
Let $\mathbb P_1(K)$ denote the real polynomials of total
degree at most one on the triangle $K$.  The piecewise affine
CR space and its boundary-mean-zero part are, with $[w]$ denoting
the difference of the two polynomial traces on an interior edge,
\begin{equation}\label{eq:spaces}
 \begin{aligned}
 W_h&=\{w\in L^2(P):w|_K\in\mathbb P_1(K),\ 
             \int_e[w]\dd s=0\text{ on every interior edge }e\},\\
 W_h^0&=\{w\in W_h:\int_\Gamma w\dd s=0\},\\
 V_h^0&=V^0(P)\cap\{v\in C(\overline P):v|_K\in\mathbb P_1(K)\}.
 \end{aligned}
\end{equation}
On the sum space $H^1(P)+W_h$ the broken gradient form is
\begin{equation}\label{eq:brokenforms}
 a_h(f,g)=\sum_{K\in\mathcal T_h}\int_K\nabla f\cdot\nabla g\dd x,
 \quad b_h(f,g)=\sum_{e\in\mathcal E_{\partial,h}}
                   \int_e(f|_K)(g|_K)\dd s,
\end{equation}
where $K$ is the unique triangle adjacent to each physical edge.
For piecewise $H^1$ functions we write
$a_K(f,g)=\int_K\nabla f\cdot\nabla g\dd x$ for the local energy.
On $H^1(P)$ the forms $a_h$ and $b_h$ in~\eqref{eq:brokenforms}
agree with $a_P$ and $b_P$ in~\eqref{eq:forms}, respectively.
Let $I_h:H^1(P)\to W_h$ denote
the CR edge-average interpolation operator: on each edge its affine
trace has the same edge mean as the original function.  These
means are defined by the $H^1$ trace on each triangle.  For an
affine function they equal its values at the three edge midpoints;
since those points are noncollinear, the three means determine a
unique affine interpolant.  The two interpolants therefore have
matching means on each common edge.

\section{The two-energy transfer principle}
\label{sec:analysis}
For the interpolant $w=I_hu$ and residual $e_h=u-w$, the denominator
$b_P(u,u)$ of the Rayleigh quotient~\eqref{eq:minmax} splits into
three terms in~\eqref{eq:two-energy-inequality}. A discrete threshold
bounds $b_h(w,w)$, a prescribed-edge trace inequality bounds
$b_h(e_h,e_h)$, and edge-average cancellation controls the cross
term $b_h(w,e_h)$ in Theorem~\ref{thm:transfer}.

\subsection{Prescribed-edge trace control and the CR decomposition}
We retain the contribution of each physical edge before taking
any meshwise maximum.  For $K\in\mathcal T_h$ and $e\in\mathcal E_{\partial}(K)$,
let $p_e^0$ be the vertex opposite the boundary edge
$e=[p_e^-,p_e^+]$ of $K$.  With $|K|$ denoting the area of
$K$, define
\begin{equation}\label{eq:Mdef}
 \mathsf M_{K,e}=\left[\frac{p_e^-+p_e^+}{2}-p_e^0,\ 
                            \frac{p_e^+-p_e^-}{2}\right],\qquad
 \vartheta_{K,e}=\frac{|e|\,\|\mathsf M_{K,e}\|_2^2}{2|K|}.
\end{equation}
The brackets contain matrix columns; $|\cdot|$ on vectors is the
Euclidean norm, $\|\cdot\|_2$ on matrices its induced operator norm,
and a superscript $T$ denotes transpose. Reversing the endpoints of
$e$ changes the sign of the second column and leaves
$\vartheta_{K,e}$ unchanged. Define
\begin{equation}\label{eq:localconstants}
 \begin{aligned}
 c_K&=\sum_{e\in\mathcal E_{\partial}(K)}\vartheta_{K,e},
 &c_h&=\max_{K\in\mathcal T_h}c_K,\\
 d_K&=\sum_{e\in\mathcal E_{\partial}(K)}\frac{|e|^3}{12|K|},
 &d_h&=\max_{K\in\mathcal T_h}d_K.
 \end{aligned}
\end{equation}
All physical edges of a triangle enter each sum.  Empty sums are zero.
The mesh coefficients $c_h$ and $d_h$ have dimensions of length.
Both are positive because each physical boundary edge belongs to
a nondegenerate triangle. For the cross term we pair the two
coefficients on each edge and sum over the edges of each triangle,
\begin{equation}\label{eq:gamma-local}
 \delta_{K,e}:=\frac{|e|^3}{12|K|},\qquad
 \gamma_K:=\sum_{e\in\mathcal E_{\partial}(K)}
     \sqrt{\vartheta_{K,e}\delta_{K,e}},\qquad
 \gamma_h:=\max_{K\in\mathcal T_h}\gamma_K.
\end{equation}
Thus $\gamma_h$ takes the maximum after the local contributions have
been paired.

Let
$T_\star=\{(\xi_1,\xi_2):0<\xi_1<1,\ |\xi_2|<\xi_1\}$ and
$e_\star=\{(1,\xi_2):-1<\xi_2<1\}$.
On this reference triangle the prescribed-edge estimate
of~\cite[Theorem~3.6]{NR2015} takes the form
\begin{equation}\label{eq:reftrace}
 \int_{e_\star}g^2\dd s\le\int_{T_\star}|\nabla g|^2\dd\xi
 \quad\left(g\in H^1(T_\star),\quad\int_{e_\star}g\dd s=0\right).
\end{equation}
The traces on the other two sides are unrestricted.

\begin{proof}[Proof of~\eqref{eq:reftrace}]
Split $g$ into its even and odd parts with respect to $\xi_2$.
They are orthogonal both in the $L^2(e_\star)$ pairing and in the
Dirichlet energy.  For each part, restrict it to
$0<\xi_2<\xi_1<1$ and reflect it evenly across $\xi_1=\xi_2$.
The two pieces have matching traces on the diagonal, so the reflected
function $F$ belongs to $H^1(S_\star)$ for $S_\star=(0,1)^2$.
Its energy on the square equals that of the corresponding part of $g$
on $T_\star$.  The sum of its squared $L^2$ trace norms on
$\xi_1=1$ and $\xi_2=1$ equals the squared trace norm of that part
on $e_\star$.

For the odd part, $F$ vanishes on $\xi_1=0$ and $\xi_2=0$.
Applying the fundamental theorem of calculus and Cauchy--Schwarz
on slices gives
\[
 \int_{\xi_1=1} F^2\dd s\le\|\partial_1F\|_{L^2(S_\star)}^2,
 \qquad
 \int_{\xi_2=1} F^2\dd s\le\|\partial_2F\|_{L^2(S_\star)}^2 .
\]
For the even part, $F$ has mean zero on each of the two outer
sides.  Set
$W(\xi_1,\xi_2)=F(\xi_1,\xi_2)-\int_0^1 F(\xi_1,s)\dd s$.
Then $W=F$ on $\xi_1=1$, and subtraction of the slice mean is an
$L^2$ orthogonal projection, so
$\|\partial_1W\|_{L^2(S_\star)}\le\|\partial_1F\|_{L^2(S_\star)}$.
For $f\in H^1(0,1)$ with mean $\overline f$, Cauchy--Schwarz and
integration over pairs of points give
\[
 \begin{aligned}
 \int_0^1(f-\overline f)^2\dd s
 &=\int_{0<a<b<1}(f(b)-f(a))^2\dd a\dd b\\
 &\le\int_0^1\frac{s(1-s)}{2}|f'(s)|^2\dd s
 \le\frac18\int_0^1|f'(s)|^2\dd s .
 \end{aligned}
\]
Applying this inequality on slices yields
$\|W\|_{L^2(S_\star)}^2\le\|\partial_2F\|_{L^2(S_\star)}^2/8$.
Integrate $\partial_1(\xi_1 W^2)$ on $S_\star$ and apply
$2ab\le 2a^2+b^2/2$ to obtain
\[
 \int_{\xi_1=1} F^2\dd s
 \le 3\|W\|_{L^2(S_\star)}^2+\tfrac12\|\partial_1W\|_{L^2(S_\star)}^2
 \le\tfrac38\|\partial_2F\|_{L^2(S_\star)}^2
     +\tfrac12\|\partial_1F\|_{L^2(S_\star)}^2 .
\]
Exchanging the two coordinates gives the estimate for $\xi_2=1$.
Together the two trace bounds are at most $7/8$ of the square energy.
The slicing identities apply to $H^1$ functions and their traces.
Adding the even and odd estimates proves~\eqref{eq:reftrace}.
For $g(\xi)=\xi_1\xi_2$ the two integrals both equal $2/3$,
which proves sharpness.
\end{proof}

\begin{lemma}
\label{lem:affine}
Let $K\in\mathcal T_h$, $e\in\mathcal E_\partial(K)$, and
$f\in H^1(K)$ with $\int_e f\dd s=0$.
With $\vartheta_{K,e}$ defined in~\eqref{eq:Mdef},
\begin{equation}\label{eq:affinetrace}
 \int_e f^2\dd s\le\vartheta_{K,e}\int_K|\nabla f|^2\dd x.
\end{equation}
\end{lemma}
\begin{proof}
Set $\mathcal F_{K,e}(\xi)=p_e^0+\mathsf M_{K,e}\xi$ and
$\widehat f=f\circ\mathcal F_{K,e}$.  This affine bijection
maps $T_\star$ to $K$ and $e_\star$ to $e$, so
\begin{equation}\label{eq:affine-change}
 |\det\mathsf M_{K,e}|=|K|,\qquad
 \dd s_e=\frac{|e|}{2}\dd s_{e_\star},\qquad
 \nabla_\xi\widehat f
   =\mathsf M_{K,e}^{T}(\nabla f)\circ\mathcal F_{K,e}.
\end{equation}
In particular $\int_{e_\star}\widehat f=0$.  Applying
\eqref{eq:reftrace} and~\eqref{eq:affine-change} gives
\begin{align*}
 \int_e f^2\dd s
 &=\frac{|e|}{2}\int_{e_\star}\widehat f^2\dd s
 \le\frac{|e|}{2}\int_{T_\star}|\nabla_\xi\widehat f|^2\dd\xi\\
 &=\frac{|e|}{2|K|}\int_K|\mathsf M_{K,e}^T\nabla f|^2\dd x
 \le\frac{|e|\,\|\mathsf M_{K,e}\|_2^2}{2|K|}
             \int_K|\nabla f|^2\dd x.
\end{align*}
The last coefficient is~\eqref{eq:Mdef}; the absolute determinant
also covers orientation-reversing maps.
\end{proof}

The CR edge degrees of freedom preserve averages on every
triangle edge.  In the next lemma this observation yields energy
orthogonality as well as a sharper boundary cross-term estimate.

\begin{lemma}
\label{lem:split}
For $u\in V^0(P)$ put $w=I_hu$ and $e_h=u-w$ (understood triangle by
triangle).  Define
$X_K=a_K(w,w)$, $Y_K=a_K(e_h,e_h)$,
$X=\sum_KX_K=a_h(w,w)$, and $Y=\sum_KY_K=a_h(e_h,e_h)$.
Then
\begin{equation}\label{eq:energy-split}
 X\ge0,\quad Y\ge0,\quad X+Y=a_P(u,u),\quad w\in W_h^0.
\end{equation}
Moreover,
\begin{equation}\label{eq:residual-cross}
 b_h(e_h,e_h)\le c_hY,\qquad
 |b_h(w,e_h)|\le\gamma_h\sqrt{XY}
                   \le\sqrt{c_hd_h}\sqrt{XY}.
\end{equation}
\end{lemma}
\begin{proof}
For every $K\in\mathcal T_h$ and every edge $e\subset\partial K$,
the edge-average condition gives $\int_e e_h\dd s=0$.
If $\nu_{K,e}$ is the outward unit normal to $K$ along $e$,
the divergence theorem and the constant gradient of
$z_h|_K\in\mathbb P_1(K)$ imply, for any $z_h\in W_h$,
\[
 \begin{aligned}
 a_K(e_h,z_h)
 &=\nabla z_h|_K\cdot\int_K\nabla e_h\dd x\\
 &=\nabla z_h|_K\cdot
   \sum_{e\subset\partial K}\nu_{K,e}\int_e e_h\dd s=0.
 \end{aligned}
\]
Summing over all elements yields
\begin{equation}\label{eq:cr-full-orthogonality}
 a_h(e_h,z_h)=0\qquad(z_h\in W_h).
\end{equation}
Taking $z_h=w$ proves the Pythagorean identity
in~\eqref{eq:energy-split}.  The interpolation matches the mean
of $u$ on every physical boundary edge, so
$\int_\Gamma w=\int_\Gamma u=0$; hence $w\in W_h^0$.

Summing the boundary contributions triangle by triangle gives
\begin{equation}\label{eq:residual-sum}
 \begin{aligned}
 b_h(e_h,e_h)
 &=\sum_{K\in\mathcal T_h}\sum_{e\in\mathcal E_\partial(K)}
           \int_e e_h^2\dd s\\
 &\le\sum_{K\in\mathcal T_h}
       \left(\sum_{e\in\mathcal E_\partial(K)}\vartheta_{K,e}\right)Y_K
 =\sum_Kc_KY_K\le c_hY,
 \end{aligned}
\end{equation}
where the inequality uses~\eqref{eq:affinetrace}.
For a boundary edge $e\subset\partial K$ define its edge mean
$\overline w_e=|e|^{-1}\int_e w\dd s$.  Choose any unit tangent $\tau_e$ along $e$ and write
$\partial_{\tau_e}w=\nabla w\cdot\tau_e$.
Parametrize $e$ by signed arclength $s\in[-|e|/2,|e|/2]$
from its midpoint.  The affine trace satisfies
$w(s)-\overline w_e=s\,\partial_{\tau_e}w$; hence
\begin{equation}\label{eq:edge-variation}
 \int_e(w-\overline w_e)^2\dd s
 =\frac{|e|^3}{12}(\partial_{\tau_e} w)^2
 \le\frac{|e|^3}{12|K|}\,a_K(w,w).
\end{equation}
Since $\int_e e_h\dd s=0$, the mean-value term drops out:
$\int_e w e_h\dd s=\int_e(w-\overline w_e)e_h\dd s$.
Combining~\eqref{eq:edge-variation} and~\eqref{eq:affinetrace}
with the local energies in the statement yields the \emph{edgewise} estimate
\begin{equation}\label{eq:local-cross-edge}
 \left|\int_e we_h\dd s\right|
 \le \sqrt{\delta_{K,e}\vartheta_{K,e}}\,
       X_K^{1/2}Y_K^{1/2}.
\end{equation}
Summing first over the boundary edges of the same triangle, then
over triangles, gives
\begin{align*}
 |b_h(w,e_h)|
 &\le\sum_{K\in\mathcal T_h}
    \Big(\sum_{e\in\mathcal E_{\partial}(K)}
      \sqrt{\delta_{K,e}\vartheta_{K,e}}\Big)
       \sqrt{X_KY_K}\\
 &\le \gamma_h\sum_{K\in\mathcal T_h}\sqrt{X_KY_K}
 \le \gamma_h\sqrt{\sum_K X_K}\sqrt{\sum_KY_K}
 =\gamma_h\sqrt{XY}.
\end{align*}
For each $K$, Cauchy--Schwarz in the finite edge sum shows
\[
 \Big(\sum_{e\in\mathcal E_{\partial}(K)}
      \sqrt{\delta_{K,e}\vartheta_{K,e}}\Big)^2
 \le \Big(\sum_e\vartheta_{K,e}\Big)
      \Big(\sum_e\delta_{K,e}\Big)
 \le c_hd_h.
\]
Maximizing over $K$ proves $\gamma_h^2\le c_hd_h$ and hence
both inequalities in~\eqref{eq:residual-cross}.
\end{proof}

\subsection{Transfer from a discrete threshold}
A single quadratic form gives the transfer estimate for any admissible
bound on the boundary cross term.
\begin{theorem}\label{thm:transfer}
Let $P$, $\mathcal T_h$, $W_h^0$, $a_h,b_h$ and $I_h$ satisfy
Section~\ref{sec:setting}.  Suppose $t_h>0$ and $\beta_h\ge0$ satisfy
\begin{equation}\label{eq:cr-threshold}
 a_h(w,w)\ge t_hb_h(w,w)\quad(w\in W_h^0),
\end{equation}
and
\begin{equation}\label{eq:cross-hypothesis}
 |b_h(I_hu,u-I_hu)|\le\beta_h\sqrt{XY}
 \qquad(u\in V^0(P)),
\end{equation}
where $X,Y$ are the nonnegative energies in Lemma~\ref{lem:split}.
With $c_h$ from~\eqref{eq:localconstants}, set
\begin{equation}\label{eq:transfer-matrix}
 \mathsf H_h(\beta_h)=
 \begin{pmatrix}t_h^{-1}&\beta_h\\\beta_h&c_h\end{pmatrix},\qquad
 L_h(\beta_h)=
 \frac{2}{t_h^{-1}+c_h+\sqrt{(t_h^{-1}-c_h)^2+4\beta_h^2}}.
\end{equation}
Here $\lambda_{\max}(\mathsf S)$ denotes the largest eigenvalue
of a real symmetric matrix $\mathsf S$.
Then $\lambda_{\max}(\mathsf H_h(\beta_h))=L_h(\beta_h)^{-1}>0$
and $\sigma_1(P)\ge L_h(\beta_h)$.  In particular,
\begin{equation}\label{eq:two-energy-result}
 L_{\rm two}:=L_h(\sqrt{c_hd_h})\le\sigma_1(P),
 \qquad L_{\rm loc}:=L_h(\gamma_h)\le\sigma_1(P),
 \qquad L_{\rm two}\le L_{\rm loc}.
\end{equation}
If $\gamma_h^2<c_hd_h$, then $L_{\rm loc}>L_{\rm two}$.
For $R>0$, the conditions
\begin{equation}\label{eq:sylvester}
 R>t_h^{-1},\qquad
 (R-t_h^{-1})(R-c_h)>\beta_h^2
\end{equation}
imply $\sigma_1(P)>R^{-1}$.
\end{theorem}
\begin{proof}
Fix $u\in V^0(P)$ and use the decomposition of
Lemma~\ref{lem:split}.  Equations~\eqref{eq:cr-threshold},
\eqref{eq:cross-hypothesis} and~\eqref{eq:residual-cross} give
\begin{equation}\label{eq:two-energy-inequality}
 b_P(u,u)=b_h(w,w)+2b_h(w,e_h)+b_h(e_h,e_h)
 \le t_h^{-1}X+2\beta_h\sqrt{XY}+c_hY.
\end{equation}
For $\mathbf s=(\sqrt X,\sqrt Y)^T$, the symmetric matrix
Rayleigh inequality and~\eqref{eq:energy-split} yield
\begin{equation}\label{eq:matrix-transfer-chain}
 b_P(u,u)\le\mathbf s^T\mathsf H_h(\beta_h)\mathbf s
 \le\lambda_{\max}(\mathsf H_h(\beta_h))\,a_P(u,u).
\end{equation}
The characteristic equation of the symmetric matrix is
\[
 \lambda^2-(t_h^{-1}+c_h)\lambda+t_h^{-1}c_h-\beta_h^2=0,
\]
whose larger root is $L_h(\beta_h)^{-1}\ge t_h^{-1}>0$.
When $b_P(u,u)>0$, divide~\eqref{eq:matrix-transfer-chain}
by $b_P(u,u)$ and take the minimum in~\eqref{eq:minmax}.
The estimate~\eqref{eq:matrix-transfer-chain} also holds when a
component energy or the boundary norm vanishes.

The cross-term estimate~\eqref{eq:residual-cross} permits both
$\beta_h=\sqrt{c_hd_h}$ and $\beta_h=\gamma_h$
in~\eqref{eq:transfer-matrix}. Since $L_h$ is strictly decreasing
on $[0,\infty)$, the bound $L_{\rm two}\le L_{\rm loc}$
in~\eqref{eq:two-energy-result} is strict when $\gamma_h^2<c_hd_h$.
Finally,~\eqref{eq:sylvester} is Sylvester's criterion for
$RI_2-\mathsf H_h(\beta_h)\succ0$.  Consequently
\[
 0<\lambda_{\max}(\mathsf H_h(\beta_h))<R,
 \qquad \sigma_1(P)\ge L_h(\beta_h)>R^{-1}.
\]
\end{proof}

\subsection{Retaining the physical-edge directions}
On a triangle with two or more physical edges, their tangents act on
the same gradient $\nabla(I_hu)|_K$. Retaining these directions can reduce
the global coefficient in the boundary cross-term estimate.
\begin{theorem}
\label{thm:angle-transfer}
Let $P$ and $\mathcal T_h$ satisfy Section~\ref{sec:setting}, and
let $t_h>0$ satisfy~\eqref{eq:cr-threshold}.  Choose either unit
tangent $\tau_e$ on each physical edge.  Put
\[
 \omega_{K,e}=\sqrt{\vartheta_{K,e}\delta_{K,e}},
\]
and define
\begin{equation}\label{eq:angle-coefficient}
 \eta_K:=\max_{(\varepsilon_e)\in\{-1,1\}^{\mathcal E_\partial(K)}}
 \left|\sum_{e\in\mathcal E_\partial(K)}
        \varepsilon_e\omega_{K,e}\tau_e\right|,
 \qquad \eta_h:=\max_{K\in\mathcal T_h}\eta_K,
\end{equation}
where the norm is Euclidean and the maximum of an empty edge
sum is zero.  For every $u\in V^0(P)$,
\begin{equation}\label{eq:angular-cross}
 |b_h(I_hu,u-I_hu)|\le\eta_h\sqrt{XY},
 \qquad 0\le\eta_h\le\gamma_h\le\sqrt{c_hd_h},
\end{equation}
with $X,Y$ from Lemma~\ref{lem:split}.  Consequently,
\begin{equation}\label{eq:angle-bound}
 \sigma_1(P)\ge L_{\rm ang}:=
 \frac{2}{t_h^{-1}+c_h+
 \sqrt{(t_h^{-1}-c_h)^2+4\eta_h^2}}
 \ge L_{\rm loc}\ge L_{\rm two}.
\end{equation}
Let $\mathcal M_h=\{K\in\mathcal T_h:\gamma_K=\gamma_h\}$.
Then $\eta_h<\gamma_h$ if and only if every $K\in\mathcal M_h$
has at least two physical boundary edges.
In that case
$L_{\rm ang}>L_{\rm loc}$.
For any $R>0$ satisfying
\begin{equation}\label{eq:angular-sylvester}
 R>t_h^{-1},\qquad
 (R-t_h^{-1})(R-c_h)>\eta_h^2,
\end{equation}
we have $\sigma_1(P)>R^{-1}$.
\end{theorem}
\begin{proof}
Let $w=I_hu$, $e_h=u-w$, and write
$X_K=|K|\,|\nabla(w|_K)|^2$ and
$Y_K=\int_K|\nabla e_h|^2\,\mathrm dx$.
When $X_K=0$, $w$ is constant on $K$, so the vanishing mean
of $e_h$ on each edge makes all boundary cross integrals on $K$
zero.  Otherwise put
$\mathbf v_K=\nabla(w|_K)/|\nabla(w|_K)|$.
Since $\int_e e_h\dd s=0$, Cauchy--Schwarz on $e$, the trace
estimate~\eqref{eq:affinetrace}, and the tangential derivative identity
in~\eqref{eq:edge-variation} give
\begin{equation}\label{eq:angular-edge-estimate}
 \left|\int_e we_h\,\mathrm ds\right|
 \le\omega_{K,e}\,|\mathbf v_K\cdot\tau_e|\sqrt{X_KY_K}.
\end{equation}
For any unit vector $\mathbf v\in\mathbb R^2$,
\begin{equation}\label{eq:angle-support}
\begin{aligned}
 \sum_{e\in\mathcal E_\partial(K)}
       \omega_{K,e}|\mathbf v\cdot\tau_e|
 &=\max_{\varepsilon_e\in\{-1,1\}}
       \mathbf v\cdot
       \sum_e\varepsilon_e\omega_{K,e}\tau_e\\
 &\le\max_{\varepsilon_e\in\{-1,1\}}
       \left|\sum_e\varepsilon_e\omega_{K,e}\tau_e\right|
 =\eta_K.
\end{aligned}
\end{equation}
Summing~\eqref{eq:angular-edge-estimate} over the physical
edges of each triangle, and then applying Cauchy--Schwarz to
$\sum_K\sqrt{X_KY_K}$, proves the first estimate of
\eqref{eq:angular-cross}.  The triangle inequality gives
$\eta_K\le\sum_e\omega_{K,e}$; maximization and
\eqref{eq:residual-cross} give the remaining inequalities.
Theorem~\ref{thm:transfer} with $\beta_h=\eta_h$, together
with the monotonicity of $L_h$, now gives~\eqref{eq:angle-bound}.

Reversing $\tau_e$ relabels $\varepsilon_e$, so the definition is
orientation-independent.  The equality condition in the Euclidean
triangle inequality gives, for every boundary triangle,
\begin{equation}\label{eq:angle-equality}
 \eta_K=\gamma_K
 \iff \text{all positive-weight tangents on $K$ are parallel up to sign}.
\end{equation}
All boundary weights are positive and $\gamma_h>0$.  Since the
mesh is finite and $\eta_K\le\gamma_K\le\gamma_h$,
\begin{equation}\label{eq:angle-maximizers}
 \eta_h=\gamma_h
 \iff\exists K\in\mathcal M_h:\eta_K=\gamma_K.
\end{equation}
Equations~\eqref{eq:angle-equality}--\eqref{eq:angle-maximizers},
and the nonparallel sides of a nondegenerate triangle, prove the
stated equivalence.  Strict monotonicity of the square root in
\eqref{eq:transfer-matrix} gives $L_{\rm ang}>L_{\rm loc}$ when
$\eta_h<\gamma_h$.  The final assertion is
\eqref{eq:sylvester} with $\beta_h=\eta_h$.
\end{proof}

\begin{remark}\label{rem:angle-gain}
For exactly two physical edges with weights $\omega_1,\omega_2>0$,
expanding the two possible relative signs gives
\begin{equation}\label{eq:twoedge-angular}
 \eta_K^2=\omega_1^2+\omega_2^2+
 2\omega_1\omega_2|\tau_1\cdot\tau_2|.
\end{equation}
For nonparallel sides,
$(\omega_1+\omega_2)^2-\eta_K^2
=2\omega_1\omega_2(1-|\tau_1\cdot\tau_2|)>0$.
If every boundary triangle has a single physical edge, then
$\eta_h=\gamma_h$ and $L_{\rm ang}=L_{\rm loc}$. Both bounds use
the same discrete inequality~\eqref{eq:cr-threshold}.
\end{remark}

\section{Comparison of lower bounds and a criterion for spectral separation}
\label{sec:comparison}
The scalar and two-energy bounds use the same discrete threshold
$t_h$ and residual coefficient $c_h$. We compare the bounds and
determine when they exceed a prescribed target. The conforming
bound uses the same $c_h$ together with a conforming threshold
and an estimate on the energy-orthogonal complement.

\subsection{The scalar lower bound and the separation threshold}
Fix the admissible threshold $t_h>0$ and the residual coefficient
$c_h>0$ of Theorem~\ref{thm:transfer}, and write
$\mu_h=t_h^{-1}$ throughout this section.  For $s\ge0$, set
\begin{equation}\label{eq:transfer-discriminant}
 D_h(s):=\sqrt{(\mu_h-c_h)^2+4s^2}.
\end{equation}
The scalar projection formula is
\begin{equation}\label{eq:ordinary}
 L_{\rm ord}=(t_h^{-1}+c_h)^{-1}.
\end{equation}
The next proposition identifies both the gain over this formula
and the discrete threshold needed to exceed a prescribed target.
\begin{proposition}
\label{prop:comparison}
Under Theorem~\ref{thm:transfer}, $L_{\rm ord}\le\sigma_1(P)$ and
\begin{equation}\label{eq:dominance}
 L_h(\beta_h)>L_{\rm ord}
 \quad\Longleftrightarrow\quad \beta_h^2<c_h/t_h.
\end{equation}
Equality and the reverse inequality correspond to equality and
the reverse inequality on the right.  For a target $U>0$, put $R=U^{-1}$.  Then
\begin{equation}\label{eq:decision}
 L_h(\beta_h)>U
 \quad\Longleftrightarrow\quad
 R>\mu_h\ \hbox{ and }\ (R-\mu_h)(R-c_h)>\beta_h^2.
\end{equation}
With $U,c_h,\beta_h$ fixed, there exists an algebraic
threshold $t_h>0$ satisfying~\eqref{eq:decision} if and only if
$1-c_hU-\beta_h^2U^2>0$. Under this condition its possible values
are exactly
\begin{equation}\label{eq:threshold-required}
 t_h>\frac{U(1-c_hU)}{1-c_hU-\beta_h^2U^2}.
\end{equation}
A finite-element threshold entering this criterion must also
satisfy~\eqref{eq:cr-threshold}.
\end{proposition}
\begin{proof}
For the same $w,e_h,X,Y$ as in Lemma~\ref{lem:split},
\[
 b_P(u,u)^{1/2}\le\sqrt{t_h^{-1}X}+\sqrt{c_hY}
 \le\sqrt{t_h^{-1}+c_h}\sqrt{X+Y}.
\]
Thus~\eqref{eq:minmax} yields~\eqref{eq:ordinary}.
Using $D_h$ from~\eqref{eq:transfer-discriminant}, rationalization gives
\begin{equation}\label{eq:comparison-identity}
 L_{\rm ord}^{-1}-L_h(\beta_h)^{-1}
 =\frac{\mu_h+c_h-D_h(\beta_h)}{2}
 =\frac{2(\mu_h c_h-\beta_h^2)}{\mu_h+c_h+D_h(\beta_h)}.
\end{equation}
Its denominator is positive.  Inversion reverses the order of
positive numbers, proving~\eqref{eq:dominance} and both other cases.
Moreover, $L_h(\beta_h)>U$ is equivalent to
$RI_2-\mathsf H_h(\beta_h)\succ0$.  Sylvester's criterion proves
\eqref{eq:decision}; its two inequalities also imply $R>c_h$.
When $R>c_h$, the determinant condition in~\eqref{eq:decision}
is equivalent to
\[
 \mu_h<R-\frac{\beta_h^2}{R-c_h}
 =\frac{1-c_hU-\beta_h^2U^2}{U(1-c_hU)}.
\]
The right side must be positive because $\mu_h>0$.
If $1-c_hU-\beta_h^2U^2>0$, then $1-c_hU>0$ as well.
Inverting the positive bound on $\mu_h=1/t_h$ yields
\eqref{eq:threshold-required}.  Conversely, if
$1-c_hU-\beta_h^2U^2>0$, then~\eqref{eq:threshold-required} implies
$\mu_h<R-\beta_h^2/(R-c_h)\le R$ and the strict determinant
inequality. Thus~\eqref{eq:decision} follows.
\end{proof}

\begin{remark}\label{rem:decision}
For $R=U^{-1}>\max(t_h^{-1},c_h)$, define
\[
 \mathcal B_h(U)=(R-t_h^{-1})(R-c_h).
\]
By~\eqref{eq:decision},
$\eta_h^2<\mathcal B_h(U)\le\gamma_h^2$ yields
$L_{\rm loc}\le U<L_{\rm ang}\le\sigma_1(P)$.
If another bounded connected Lipschitz polygon $P'$ satisfies
$\sigma_1(P')<U$, the non-strict condition
$L_h(\beta_h)\ge U$ also gives strict separation.
\end{remark}

\begin{remark}\label{rem:scalar-fallback}
The scalar formula has the form of~\cite[Theorem~2.4]{YXL2019};
here we derive it for the pure Steklov energy.  Boundary Cauchy--Schwarz gives
\[
 |b_h(w,e_h)|\le\sqrt{b_h(w,w)b_h(e_h,e_h)}
 \le\sqrt{c_h/t_h}\sqrt{XY}.
\]
Substitution in~\eqref{eq:transfer-matrix} gives
\begin{equation}\label{eq:safe-fallback}
 \begin{aligned}
 L_h(\sqrt{c_h/t_h})&=L_{\rm ord},\\
 L_h\bigl(\min\{\beta_h,\sqrt{c_h/t_h}\}\bigr)
   &=\max\{L_h(\beta_h),L_{\rm ord}\},\\
 L_h(\beta_h)&\le t_h.
 \end{aligned}
\end{equation}
The last inequality follows from
$\lambda_{\max}(\mathsf H_h(\beta_h))\ge t_h^{-1}$.
In particular, $t_h>U$ is a necessary condition for any of
the two-energy lower bounds $L_h(\beta_h)$ to exceed $U$.
For $\beta_h=\sqrt{c_hd_h}$,~\eqref{eq:dominance} becomes
$d_h<t_h^{-1}$.  In the algebraic limit $c_h=\beta_h=0$,
$L_h(0)=t_h$. On the nondegenerate polygonal meshes considered here,
$c_h>0$.
\end{remark}

\subsection{Quantitative gains and the transfer correction}
At a fixed threshold $t_h$, we estimate the gain from retaining
edge directions and the difference between $t_h$ and the resulting
continuous lower bound.

\begin{proposition}\label{prop:angle-gain}
Assume the hypotheses of Theorem~\ref{thm:angle-transfer}, and use
$\mu_h$ and $D_h$ from~\eqref{eq:transfer-discriminant}.
If $\eta_h<\gamma_h$, then
\begin{equation}\label{eq:angle-gain-identity}
 L_{\rm ang}-L_{\rm loc}
 =\frac{8(\gamma_h^2-\eta_h^2)}
 {(D_h(\gamma_h)+D_h(\eta_h))
  (\mu_h+c_h+D_h(\gamma_h))(\mu_h+c_h+D_h(\eta_h))}>0.
\end{equation}
If also $t_hc_h<1$, then
\begin{equation}\label{eq:angle-gain-upper}
 0<L_{\rm ang}-L_{\rm loc}
 \le \frac{t_h^3(\gamma_h^2-\eta_h^2)}{1-t_hc_h}.
\end{equation}
When $\eta_h=\gamma_h$, the gain vanishes.
\end{proposition}
\begin{proof}
For fixed $t_h$ and $c_h$,~\eqref{eq:transfer-matrix} gives
\[
 L_h(\eta_h)-L_h(\gamma_h)
 =\frac{2(D_h(\gamma_h)-D_h(\eta_h))}
 {(\mu_h+c_h+D_h(\eta_h))(\mu_h+c_h+D_h(\gamma_h))}.
\]
Since $\gamma_h>\eta_h\ge0$, we have
$D_h(\gamma_h)>D_h(\eta_h)\ge0$ and hence
\[
 D_h(\gamma_h)-D_h(\eta_h)
 =\frac{4(\gamma_h^2-\eta_h^2)}
        {D_h(\gamma_h)+D_h(\eta_h)}.
\]
Substitution proves~\eqref{eq:angle-gain-identity}, using
$L_{\rm ang}=L_h(\eta_h)$ and $L_{\rm loc}=L_h(\gamma_h)$.
If $t_hc_h<1$, then $\mu_h>c_h$, so $D_h(s)\ge \mu_h-c_h$ and
$\mu_h+c_h+D_h(s)\ge2\mu_h$.  The denominator in
\eqref{eq:angle-gain-identity} is consequently at least
$8\mu_h^2(\mu_h-c_h)>0$.  The identity
$1/[\mu_h^2(\mu_h-c_h)]=t_h^3/(1-t_hc_h)$ gives
\eqref{eq:angle-gain-upper}.  Equality of the two coefficients
gives equality of the two bounds by~\eqref{eq:transfer-matrix}.
\end{proof}

The next estimate applies to any admissible cross coefficient;
its mesh-size conclusion applies to the three geometric coefficients
proved in Section~\ref{sec:analysis}.
\begin{corollary}
\label{cor:correction}
Under Theorem~\ref{thm:transfer}, assume $t_hc_h<1$.  Then
\begin{equation}\label{eq:correction}
 0\le t_h-L_h(\beta_h)
 \le\frac{t_h^3\beta_h^2}{1-t_hc_h}.
\end{equation}
For each geometric choice $\beta_h=\eta_h$, $\beta_h=\gamma_h$ or
$\beta_h=\sqrt{c_hd_h}$, one may replace $\beta_h^2$ by $c_hd_h$
on the right-hand side.
For a family of the triangulations in Section~\ref{sec:setting},
suppose $h\to0$,
$h_K^2/|K|\le\kappa_{\rm sr}$ uniformly in $K,h$, and
$0<t_h\le T$ for fixed $\kappa_{\rm sr},T>0$.  Then
\begin{equation}\label{eq:shape-regular-coefficients}
 c_h\le\frac{15\kappa_{\rm sr}}8h,
 \qquad d_h\le\frac{\kappa_{\rm sr}}4h.
\end{equation}
For any of the three geometric choices, whenever
$h\le4/(15\kappa_{\rm sr}T)$,
\begin{equation}\label{eq:transfer-quadratic-correction}
 0\le t_h-L_h(\beta_h)
 \le\frac{15T^3\kappa_{\rm sr}^2}{16}h^2.
\end{equation}
\end{corollary}
\begin{proof}
Put
$\epsilon_h=\lambda_{\max}(\mathsf H_h(\beta_h))-\mu_h\ge0$;
the nonnegativity follows by testing the matrix Rayleigh quotient
on $(1,0)^T$.  For the matrix $\mathsf H_h(\beta_h)$
in~\eqref{eq:transfer-matrix}, the characteristic equation at
$\lambda=\mu_h+\epsilon_h$ reads
\[
 \epsilon_h(\mu_h+\epsilon_h-c_h)=\beta_h^2.
\]
Since $\mu_h-c_h>0$, it follows that
$0\le\epsilon_h\le\beta_h^2/(\mu_h-c_h)$.  Therefore
\[
 t_h-L_h(\beta_h)
 =\frac1{\mu_h}-\frac1{\mu_h+\epsilon_h}
 =\frac{\epsilon_h}{\mu_h(\mu_h+\epsilon_h)}
 \le\frac{\beta_h^2}{\mu_h^2(\mu_h-c_h)},
\]
which is~\eqref{eq:correction}.  This also covers $\beta_h=0$.

To establish~\eqref{eq:shape-regular-coefficients}, note that
$|e|\le h_K$ and a triangle has at most three physical edges.
Consequently
\[
 d_K\le\frac{3h_K^3}{12|K|}
       \le\frac{\kappa_{\rm sr}}4h_K.
\]
The columns of~\eqref{eq:Mdef} have norms at most $h_K$ and
$h_K/2$.  The squared Euclidean operator norm is bounded by the
sum of squared column norms, so
$\|\mathsf M_{K,e}\|_2^2\le5h_K^2/4$.  Hence
\[
 c_K\le\frac{3h_K}{2|K|}\frac{5h_K^2}{4}
       \le\frac{15\kappa_{\rm sr}}8h_K.
\]
Taking the maxima proves~\eqref{eq:shape-regular-coefficients}.
For the stated range of $h$, these inequalities imply
$t_hc_h\le1/2$ and
$\beta_h^2\le c_hd_h\le15\kappa_{\rm sr}^2h^2/32$.
Substituting in~\eqref{eq:correction} proves
\eqref{eq:transfer-quadratic-correction}.
\end{proof}

\begin{remark}
\label{rem:transfer-loss}
Estimate~\eqref{eq:transfer-quadratic-correction} measures the
transfer correction $t_h-L_h(\beta_h)$; a bound for the discrete
spectral error $|t_h-\sigma_1(P)|$ requires separate analysis.
The same mesh assumptions and~\eqref{eq:angle-gain-upper}
give the upper estimate $L_{\rm ang}-L_{\rm loc}=O(h^2)$.
By Remark~\ref{rem:angle-gain}, the difference vanishes if each
boundary triangle has a single physical edge.
The restriction $t_hc_h<1$ also has an algebraic role: if
$t_hc_h=1$, then~\eqref{eq:transfer-matrix} gives
\begin{equation}\label{eq:degenerate-transfer}
 L_h(\beta_h)=\frac{t_h}{1+t_h\beta_h},\qquad
 t_h-L_h(\beta_h)=\frac{t_h^2\beta_h}{1+t_h\beta_h}.
\end{equation}
At $t_hc_h=1$ the leading correction is therefore linear in
$\beta_h$ as $\beta_h\to0$.
\end{remark}

\subsection{A conforming lower bound}
The conforming lower bound uses the same residual coefficient $c_h$.
It also requires a trace estimate on the energy-orthogonal complement
of $V_h^0$ in $W_h^0$.
Let $\Pi_h^{\rm c}:V^0(P)+W_h^0\to V_h^0$ be defined by
\begin{equation}\label{eq:conforming-projection}
 a_h(\Pi_h^{\rm c}v,z_h)=a_h(v,z_h)
 \qquad(z_h\in V_h^0).
\end{equation}
The broken energy is positive definite on the sum space: zero
energy implies an elementwise constant function; common edge
means, edge-connectedness and zero boundary mean force that
constant to vanish.  Therefore the finite Gram matrix on $V_h^0$
is positive definite, which proves existence and uniqueness in
\eqref{eq:conforming-projection}.

Define the squared error quotients
\begin{equation}\label{eq:rhofactors}
 \begin{aligned}
 \rho_{\rm apx}^2&=\sup_{\substack{v\in V^0(P)\\
                      a_h(v-I_hv,v-I_hv)>0}}
 \frac{b_h(v-I_hv,v-I_hv)}{a_h(v-I_hv,v-I_hv)},\\
 \rho_{\rm dis}^2&=\sup_{\substack{z_h\in W_h^0\\
             a_h(z_h-\Pi_h^{\rm c}z_h,z_h-\Pi_h^{\rm c}z_h)>0}}
 \frac{b_h(z_h-\Pi_h^{\rm c}z_h,z_h-\Pi_h^{\rm c}z_h)}
      {a_h(z_h-\Pi_h^{\rm c}z_h,z_h-\Pi_h^{\rm c}z_h)}.
 \end{aligned}
\end{equation}
An empty supremum is zero.  Equation~\eqref{eq:residual-sum}
gives $\rho_{\rm apx}^2\le c_h$.
The next reduction is the pure Steklov instance of
\cite[Theorem~6.1, Remark~6.3 and Theorem~A.3]{CS2026}.
In this specialization the approximation term is bounded by the
same residual coefficient $c_h$ as in Theorem~\ref{thm:transfer}.

\begin{lemma}
\label{lem:conformingreduction}
For $P$, $\mathcal T_h$, $V_h^0$ and $\Pi_h^{\rm c}$ defined in
Section~\ref{sec:setting} and~\eqref{eq:conforming-projection},
assume $\chi_h\ge\rho_{\rm dis}^2$ and $\ell_h>0$ with
\begin{equation}\label{eq:P1threshold}
 a_P(v_h,v_h)\ge\ell_h b_P(v_h,v_h)\qquad(v_h\in V_h^0).
\end{equation}
Then
\begin{equation}\label{eq:conformingbound}
 \sigma_1(P)\ge L_{\rm C}:=(\ell_h^{-1}+c_h+\chi_h)^{-1}.
\end{equation}
\end{lemma}
\begin{proof}
For $v\in V^0(P)$ set
$e_1=v-I_hv$ and $e_2=I_hv-\Pi_h^{\rm c}v$.
By~\eqref{eq:cr-full-orthogonality} and~\eqref{eq:conforming-projection},
\begin{equation}\label{eq:projection-commutation}
 \begin{aligned}
 a_h(I_hv-\Pi_h^{\rm c}v,z_h)
 &=a_h(v-\Pi_h^{\rm c}v,z_h)-a_h(e_1,z_h)=0
       &&(z_h\in V_h^0),\\
 \Pi_h^{\rm c}I_hv&=\Pi_h^{\rm c}v,
 &a_h(e_1,e_2)&=0.
 \end{aligned}
\end{equation}
Thus $e_2=I_hv-\Pi_h^{\rm c}I_hv$ is an admissible residual
for~\eqref{eq:rhofactors}, and
\begin{equation}\label{eq:projection-Pythagoras}
 a_P(v-\Pi_h^{\rm c}v,v-\Pi_h^{\rm c}v)
       =a_h(e_1,e_1)+a_h(e_2,e_2).
\end{equation}
The trace triangle inequality,~\eqref{eq:rhofactors} and
Cauchy--Schwarz give
\begin{equation}\label{eq:conforming-error}
 \begin{aligned}
 \|v-\Pi_h^{\rm c}v\|_{L^2(\Gamma)}
 &\le\sqrt{c_ha_h(e_1,e_1)}+\sqrt{\chi_ha_h(e_2,e_2)}\\
 &\le\sqrt{c_h+\chi_h}\,
       a_P(v-\Pi_h^{\rm c}v,v-\Pi_h^{\rm c}v)^{1/2}.
 \end{aligned}
\end{equation}
Put $X_{\rm c}=a_P(\Pi_h^{\rm c}v,\Pi_h^{\rm c}v)$ and
$Y_{\rm c}=a_P(v-\Pi_h^{\rm c}v,v-\Pi_h^{\rm c}v)$.
Using~\eqref{eq:P1threshold},~\eqref{eq:conforming-error} and
$X_{\rm c}+Y_{\rm c}=a_P(v,v)$ yields
\[
 \|v\|_{L^2(\Gamma)}
 \le\sqrt{\ell_h^{-1}X_{\rm c}}+\sqrt{(c_h+\chi_h)Y_{\rm c}}
 \le\sqrt{\ell_h^{-1}+c_h+\chi_h}\,a_P(v,v)^{1/2}.
\]
Squaring and applying~\eqref{eq:minmax} proves~\eqref{eq:conformingbound}.
If an error has zero energy, it is zero in the mean-zero sum
space; the same estimates apply without forming its quotient.
\end{proof}

\begin{remark}
The one-boundary-face condition in~\cite[Lemma~6.2]{CS2026}
is a hypothesis of the local trace estimate. The general reduction
in Theorem~6.1 of that paper also applies to elements with several
boundary faces, and Remark~A.5 discusses the corresponding overlap
bound. Here~\eqref{eq:localconstants} sums the contributions of all
physical edges on each triangle. In Section~\ref{sec:numerics} we
use the same $c_h$ in the conforming and nonconforming bounds.
Table~\ref{tab:certparams} gives the CR thresholds $t_k$ at levels
two, three, and five and the conforming thresholds $\ell_k$ at levels
two and three. The high-order two-stage construction
of~\cite{LP2025} uses different spectral inputs.
\end{remark}

\section{Matrix criteria for the finite element bounds}
\label{sec:discrete}
The CR bounds use the discrete threshold~\eqref{eq:cr-threshold}.
The conforming bound~\eqref{eq:conformingbound} uses the
threshold~\eqref{eq:P1threshold} and an upper bound $\chi_h$ for
$\rho_{\rm dis}^2$ in~\eqref{eq:rhofactors}.
Boundary centering gives
matrix representations of the energy and boundary mass on the
quotient by constants. The signs of the interval pivots then give
a criterion for each matrix inequality.

\subsection{Full forms and local assembly}
We represent the CR space by its edge-average degrees of freedom.  Let $n_E=\#\mathcal E_h$ and let
$w_{\mathbf z}\in W_h$ have edge-average vector
$\mathbf z\in\R^{n_E}$, ordered from index zero.
For all $\mathbf z,\mathbf y\in\R^{n_E}$ define
\begin{equation}\label{eq:matrices}
 \begin{aligned}
 \mathbf z^T\mathsf K\mathbf y&=a_h(w_{\mathbf z},w_{\mathbf y}),\\
 \mathbf z^T\mathsf B\mathbf y&=b_h(w_{\mathbf z},w_{\mathbf y}),
 &\mathbf q^T\mathbf z&=\int_\Gamma w_{\mathbf z}\dd s.
 \end{aligned}
\end{equation}
Here $\mathsf K,\mathsf B\in\R^{n_E\times n_E}$ are symmetric
positive semidefinite and $\mathbf q\in\R^{n_E}$.
For any dimension $d$, $\mathbf1_d$ denotes the all-ones vector;
we omit its subscript only when the dimension is fixed by a product.
Because $w_{\mathbf1_{n_E}}=1$,
\begin{equation}\label{eq:constantidentities}
 \mathsf K\mathbf1_{n_E}=0,\qquad
 \mathsf B\mathbf1_{n_E}=\mathbf q,\qquad
 \mathbf1_{n_E}^T\mathbf q=|\Gamma|.
\end{equation}
Moreover,
\[
 a_h(w_{\mathbf z},w_{\mathbf z})=0
 \ \Longrightarrow\ w_{\mathbf z}|_K\text{ is constant for every }K
 \ \Longrightarrow\ \mathbf z\in\spn\{\mathbf1_{n_E}\},
\]
where the second implication uses common edge means and mesh
connectedness.  Thus $\ker\mathsf K=\spn\{\mathbf1_{n_E}\}$.

On a triangle $K$, let $\lambda_{K,i}$, $1\le i\le3$, be its
barycentric coordinates and $\phi_{K,i}=1-2\lambda_{K,i}$ the
CR basis function for the edge opposite vertex $i$.
Let $\Delta_K$ be the signed double area and put
$\mathbf h_{K,i}=\Delta_K\nabla\lambda_{K,i}$.
Then
\begin{equation}\label{eq:localstiff}
 (\mathsf K_K)_{ij}
 =4|K|\,\nabla\lambda_{K,i}\cdot\nabla\lambda_{K,j}
 =\frac{2\mathbf h_{K,i}\cdot\mathbf h_{K,j}}{|\Delta_K|}.
\end{equation}
For a physical edge $e=[p_e^-,p_e^+]$, set
$f_{e,i}^{\pm}=\phi_{K,i}(p_e^{\pm})$.
Exact integration of two affine edge traces yields
\begin{equation}\label{eq:localmass}
 (\mathsf B_e)_{ij}=\frac{|e|}{6}
  (2f_{e,i}^-f_{e,j}^-+f_{e,i}^-f_{e,j}^+
    +f_{e,i}^+f_{e,j}^-+2f_{e,i}^+f_{e,j}^+).
\end{equation}
If $e$ is opposite local vertex $1$, the three traces, up to
reversing the edge parameter $s\in[0,1]$, are
$1$, $1-2s$, and $2s-1$.  Hence
\begin{equation}\label{eq:fulltrace}
 |e|^{-1}\mathsf B_e=
 \begin{pmatrix}1&0&0\\0&1/3&-1/3\\0&-1/3&1/3\end{pmatrix}.
\end{equation}
The same integration adds $|e|$ to the component of $\mathbf q$
associated with $e$ and zero to the other two local components.
In particular, boundary mass must include the traces of basis
functions attached to the other edges of $K$.

\subsection{Centering and quotient coordinates}
Boundary centering identifies the quotient by constants with the
zero-mean subspace in grounded coordinates.
Set
\begin{equation}\label{eq:centered}
 \widetilde{\mathsf B}=\mathsf B-\mathbf q\mathbf q^T/|\Gamma|,
\end{equation}
and let $\mathcal I_E=\{1,\ldots,n_E-1\}$ be all edge indices
except zero.  For index sets $I,J$, $\mathsf S[I,J]$ denotes
the corresponding submatrix of $\mathsf S$.
Define
\begin{equation}\label{eq:grounded}
 \mathsf A=\mathsf K[\mathcal I_E,\mathcal I_E],\qquad
 \mathsf Q=\widetilde{\mathsf B}[\mathcal I_E,\mathcal I_E].
\end{equation}

\begin{lemma}\label{lem:ground}
For the matrices in~\eqref{eq:matrices}, the identities
\eqref{eq:constantidentities} and
$\ker\mathsf K=\spn\{\mathbf1_{n_E}\}$ imply
$\mathsf A\succ0$ and $\mathsf Q\succeq0$.
For every $t>0$,
\begin{equation}\label{eq:groundequiv}
 \mathsf A-t\mathsf Q\succ0
 \iff a_h(w_h,w_h)>t\,b_h(w_h,w_h)
          \quad(0\ne w_h\in W_h^0).
\end{equation}
\end{lemma}
\begin{proof}
Define the linear bijection
\begin{equation}\label{eq:ground-map}
 \begin{aligned}
 \mathcal R_h:\{\mathbf y:y_0=0\}&\longrightarrow
                   \{\mathbf z:\mathbf q^T\mathbf z=0\},\\
 \mathcal R_h\mathbf y&=\mathbf y-
       (\mathbf q^T\mathbf y/|\Gamma|)\mathbf1_{n_E},
 &\mathcal R_h^{-1}\mathbf z&=\mathbf z-z_0\mathbf1_{n_E}.
 \end{aligned}
\end{equation}
Both domains are subspaces of $\R^{n_E}$.  The inverse identities
follow from $\mathbf q^T\mathbf1_{n_E}=|\Gamma|$.
For any grounded $\mathbf y,\widehat{\mathbf y}$, write
$\mathbf z=\mathcal R_h\mathbf y$ and
$\widehat{\mathbf z}=\mathcal R_h\widehat{\mathbf y}$.
Expanding with~\eqref{eq:constantidentities} gives
\begin{equation}\label{eq:centeringidentity}
 \begin{aligned}
 \mathbf z^T\mathsf K\widehat{\mathbf z}
   &=\mathbf y^T\mathsf K\widehat{\mathbf y},\\
 \mathbf z^T\mathsf B\widehat{\mathbf z}
   &=\mathbf y^T\mathsf B\widehat{\mathbf y}
      -\frac{(\mathbf q^T\mathbf y)(\mathbf q^T\widehat{\mathbf y})}{|\Gamma|}
    =\mathbf y^T\widetilde{\mathsf B}\widehat{\mathbf y}.
 \end{aligned}
\end{equation}
For $\mathbf y=(0,\mathbf x^T)^T\ne0$, the kernel of $\mathsf K$
gives $\mathbf x^T\mathsf A\mathbf x>0$; the second identity
gives $\mathbf x^T\mathsf Q\mathbf x=b_h(w_{\mathbf z},w_{\mathbf z})\ge0$.
Finally $\mathbf x\mapsto w_{\mathbf z}$, with $\mathbf z=\mathcal R_h\bigl((0,\mathbf x^T)^T\bigr)$, is a
bijection onto $W_h^0$ preserving both forms, proving
\eqref{eq:groundequiv}.
\end{proof}

\subsection{The energy-orthogonal complement in quotient coordinates}
We use the grounded coordinates of~\eqref{eq:grounded} to describe the
energy-orthogonal complement of $V_h^0$ in $W_h^0$ that enters
$\rho_{\rm dis}^2$ in~\eqref{eq:rhofactors}. Let $n_V$ be the number of mesh vertices and
$\mathcal I_V=\{1,\ldots,n_V-1\}$.
The coefficient injection $\mathsf E\in\R^{n_E\times n_V}$
assigns weight $1/2$ to the two endpoints of each edge and zero
elsewhere.  Set
\begin{equation}\label{eq:JandC}
 \begin{aligned}
 \mathsf J&=\mathsf E[\mathcal I_E,\mathcal I_V]
       -\mathbf1_{n_E-1}\mathsf E[0,\mathcal I_V],\\
 \mathsf C&=\mathsf J^T\mathsf A,
 \end{aligned}
\end{equation}
where the subtracted term is an outer product.  Thus
$\mathsf J\in\R^{(n_E-1)\times(n_V-1)}$ is the conforming
inclusion modulo constants.  Its pulled-back forms are
\begin{equation}\label{eq:conforming-matrices}
 \mathsf A_{\rm C}=\mathsf J^T\mathsf A\mathsf J,\qquad
 \mathsf Q_{\rm C}=\mathsf J^T\mathsf Q\mathsf J.
\end{equation}
For the rational meshes in Section~\ref{sec:numerics}, every physical
edge length belongs to $\Q(\sqrt2)=\{a+b\sqrt2:a,b\in\Q\}$;
all these exact matrices therefore have entries in that field.
The conforming forms are also obtained by direct conforming assembly and centering:
endpoint averaging represents the same affine function, and
\eqref{eq:centeringidentity} preserves the two centered forms.
The next lemma identifies the exact constrained quotient.

\begin{lemma}
\label{lem:penalty}
Let $\mathsf A,\mathsf Q$ be~\eqref{eq:grounded} and let
$\mathsf J,\mathsf C$ be the inclusion and constraint matrices in
\eqref{eq:JandC}.  Then $\mathsf J$ has full column rank.
If $\chi_h>0$, $\alpha_h\ge0$, and
\begin{equation}\label{eq:penalty}
 \chi_h\mathsf A-\mathsf Q+\alpha_h\mathsf C^T\mathsf C\succ0,
\end{equation}
then
\begin{equation}\label{eq:discretequotient}
 \rho_{\rm dis}^2
 =\max_{0\ne\mathbf x\in\ker\mathsf C}
       \frac{\mathbf x^T\mathsf Q\mathbf x}{\mathbf x^T\mathsf A\mathbf x}
 <\chi_h.
\end{equation}
The maximum is defined to be zero when $\ker\mathsf C=\{0\}$.
\end{lemma}
\begin{proof}
First suppose $\mathsf J\mathbf y=0$ and let $v_i$ be the
nodal values of the conforming function with grounded coefficient
vector $(0,\mathbf y^T)^T$.  All its edge averages have one value
$s_0$.  On each triangle with vertices $i,j,k$,
\begin{equation}\label{eq:J-rank}
 v_i+v_j=v_j+v_k=v_k+v_i=2s_0
 \quad\Longrightarrow\quad v_i=v_j=v_k=s_0.
\end{equation}
The grounded vertex gives $s_0=0$, so $\mathbf y=0$ and
$\operatorname{rank}\mathsf J=n_V-1$.

For $\mathbf x\in\R^{n_E-1}$ put
$\mathbf z=\mathcal R_h\bigl((0,\mathbf x^T)^T\bigr)$.
For conforming coordinates $\mathbf y\in\R^{n_V-1}$ put
$\mathbf z_{\rm c}=\mathcal R_h\bigl((0,(\mathsf J\mathbf y)^T)^T\bigr)$.
The bilinear identities~\eqref{eq:centeringidentity} give
\begin{equation}\label{eq:kernel-pairing}
 \begin{aligned}
 a_h(w_{\mathbf z},w_{\mathbf z})&=\mathbf x^T\mathsf A\mathbf x,
 &b_h(w_{\mathbf z},w_{\mathbf z})&=\mathbf x^T\mathsf Q\mathbf x,\\
 a_h(w_{\mathbf z},w_{\mathbf z_{\rm c}})
   &=\mathbf y^T\mathsf J^T\mathsf A\mathbf x
    =\mathbf y^T\mathsf C\mathbf x.
 \end{aligned}
\end{equation}
Consequently $w_{\mathbf z}\perp_{a_h}V_h^0$ if and only if
$\mathsf C\mathbf x=0$.  Here $\perp_{a_h}$ means that all
energy pairings with $V_h^0$ vanish.
By~\eqref{eq:conforming-projection},
\[
 \{z_h-\Pi_h^{\rm c}z_h:z_h\in W_h^0\}
 =\{z_h\in W_h^0:z_h\perp_{a_h}V_h^0\}.
\]
Together with~\eqref{eq:rhofactors} and~\eqref{eq:kernel-pairing},
this proves the equality in~\eqref{eq:discretequotient}.
For $0\ne\mathbf x\in\ker\mathsf C$,~\eqref{eq:penalty} gives
\[
 0<\mathbf x^T(\chi_h\mathsf A-\mathsf Q)\mathbf x
 \quad\Longrightarrow\quad
 \frac{\mathbf x^T\mathsf Q\mathbf x}{\mathbf x^T\mathsf A\mathbf x}<\chi_h.
\]
The quotient is continuous on the compact set
$\{\mathbf x\in\ker\mathsf C:\mathbf x^T\mathsf A\mathbf x=1\}$.
It therefore attains a maximum strictly below $\chi_h$.
For a trivial kernel the prescribed value zero also satisfies this
inequality.
\end{proof}

\subsection{Interval factorization and matrix inertia}
The required exact pencils are
\begin{equation}\label{eq:threematrices}
 \mathsf A-t_h\mathsf Q,\qquad
 \mathsf A_{\rm C}-\ell_h\mathsf Q_{\rm C},\qquad
 \chi_h\mathsf A-\mathsf Q+\alpha_h\mathsf C^T\mathsf C.
\end{equation}
These centered pencils can be tested directly by outward interval
Cholesky or $LDL^T$ elimination. Alternatively, an extra scalar
coordinate represents boundary centering and leaves the uncentered
matrix block sparse.

Let $\mathsf B_0$ and $\mathbf q_0$ be the uncentered boundary
mass and integral in the grounded coordinates of a pencil, and put
$L=|\Gamma|$.  In the CR coordinates these are
$\mathsf B[\mathcal I_E,\mathcal I_E]$ and $\mathbf q$ restricted
to $\mathcal I_E$.  In the conforming coordinates use the corresponding
uncentered forms on the nodal basis with vertex zero omitted.
The three pencils in~\eqref{eq:threematrices} have the form
$\mathsf D-\tau(\mathsf B_0-\mathbf q_0\mathbf q_0^T/L)$ with
$(\mathsf D,\tau)$ equal to $(\mathsf A,t_h)$,
$(\mathsf A_{\rm C},\ell_h)$ or
$(\chi_h\mathsf A+\alpha_h\mathsf C^T\mathsf C,1)$, respectively.
For the bordered form used in the independent level-five calculation,
eliminating the last coordinate of the symmetric matrix
\begin{equation}\label{eq:bordered-pencil}
 \mathsf H_{\rm b}=
 \begin{pmatrix}
  \mathsf D-\tau\mathsf B_0 & \mathbf q_0\\
  \mathbf q_0^T & -L/\tau
 \end{pmatrix}
\end{equation}
gives the centered pencil as its Schur complement.
The eliminated scalar is strictly negative.  By Schur congruence,
the $n$-dimensional centered pencil is positive definite exactly
when $\mathsf H_{\rm b}$ has inertia $(n,1,0)$, counting positive,
negative and zero eigenvalues, respectively.

\begin{lemma}
\label{lem:interval}\label{lem:interval-chol}
Let $\mathsf H\in\R^{n\times n}$ be exact and symmetric,
$n\ge1$, and let $\mathsf P_\pi$ be a fixed permutation matrix.
Number rows and columns from zero. Let
$(\mathcal H_{ir}^{(0)})$ be a symmetric array of closed, bounded
intervals that enclose the corresponding entries of
$\mathsf P_\pi^T\mathsf H\mathsf P_\pi$.
At step $j=0,\ldots,n-1$, let $\mathcal D_j$ enclose the pivot and
$\mathcal V_{j,i}$ enclose the active column entries, $i>j$.
Require $0\notin\mathcal D_j$ and enclose every trailing entry by
\begin{equation}\label{eq:schur-interval}
 \mathcal H_{ir}^{(j+1)}\supseteq
 \mathcal H_{ir}^{(j)}-
      \mathcal V_{j,i}\mathcal V_{j,r}/\mathcal D_j
 \qquad(i,r>j).
\end{equation}
When $\inf\mathcal D_j>0$, one may instead take a closed interval
$\mathcal S_j\subset(0,\infty)$ containing
$\{\sqrt{x}:x\in\mathcal D_j\}$, enclose
$\mathcal V_{j,i}/\mathcal S_j$ in $\mathcal L_{j,i}$,
and replace the quotient in~\eqref{eq:schur-interval} by
$\mathcal L_{j,i}\mathcal L_{j,r}$.
If all $n$ steps are completed with these enclosures, the
positive and negative indices of $\mathsf H$ are the counts of
positive and negative pivot intervals, and its nullity is zero.
In particular, $n$ positive pivot intervals imply $\mathsf H\succ0$.
An omitted sparse entry must be exactly zero, and every potentially
nonzero fill-in must be updated.
\end{lemma}
\begin{proof}
Let $\mathsf H^{(0)}=\mathsf P_\pi^T\mathsf H\mathsf P_\pi$
and let $\mathsf H^{(j)}$ be its exact Schur complement after
$j$ pivots.  The induction invariant is
\begin{equation}\label{eq:interval-invariant}
 \mathsf H^{(j)}_{ir}\in\mathcal H_{ir}^{(j)}
 \quad\text{for all active }i,r.
\end{equation}
It holds at $j=0$ by hypothesis.  Write the next exact pivot as
$d_j\in\mathcal D_j$ and column entries as
$v_{j,i}\in\mathcal V_{j,i}$.  Then $d_j\ne 0$ and
\[
 \frac{v_{j,i}v_{j,r}}{d_j}
 \in\frac{\mathcal V_{j,i}\mathcal V_{j,r}}{\mathcal D_j}.
\]
Thus~\eqref{eq:schur-interval} contains
$\mathsf H^{(j)}_{ir}-v_{j,i}v_{j,r}/d_j$, which is exactly
the next Schur entry.  For the square-root version,
\[
 \sqrt{d_j}\in\mathcal S_j\subset(0,\infty),\qquad
 \frac{v_{j,i}}{\sqrt{d_j}}\in\mathcal L_{j,i},\qquad
 \frac{v_{j,i}v_{j,r}}{d_j}\in\mathcal L_{j,i}\mathcal L_{j,r},
\]
which proves~\eqref{eq:interval-invariant} for the square-root update
as well. The same inclusions hold when two operands depend on a
common exact variable.

To conclude, partition the current exact matrix into pivot $d_j$,
column $\mathbf v_j$ and trailing block $\mathsf F_j$.
For the identity matrix $I$ of that trailing dimension,
\begin{equation}\label{eq:schur-congruence}
 \begin{pmatrix}1&0\\-\mathbf v_j/d_j&I\end{pmatrix}
 \begin{pmatrix}d_j&\mathbf v_j^T\\\mathbf v_j&\mathsf F_j\end{pmatrix}
 \begin{pmatrix}1&-\mathbf v_j^T/d_j\\0&I\end{pmatrix}
 =\begin{pmatrix}d_j&0\\0&\mathsf F_j-\mathbf v_j\mathbf v_j^T/d_j\end{pmatrix}.
\end{equation}
Every transformation is invertible.  Induction makes
$\mathsf P_\pi^T\mathsf H\mathsf P_\pi$ congruent to
$\operatorname{diag}(d_0,\ldots,d_{n-1})$.  The last step has no
trailing block.  Sylvester's law of inertia gives the result since
each $d_j$ has the sign of $\mathcal D_j$.
\end{proof}

Lemma~\ref{lem:interval} applies both to direct positive-definiteness
tests of~\eqref{eq:threematrices} and to the equivalent inertia
criterion for~\eqref{eq:bordered-pencil}. The direct tests in
Section~\ref{subsec:level-five-factorization} use
dyadic endpoints with denominator $2^{p_{\rm bit}}$,
$p_{\rm bit}\in\mathbb N$, $p_{\rm bit}\ge1$.
Appendix~\ref{app:repro} specifies the integer rounding rules and
the required checks on divisors and fill-in.

\section{Steklov bounds for the Gordon--Webb--Wolpert polygons}\label{sec:numerics}
A conforming quadratic trial on $G_2$ and a CR threshold on $G_1$
give opposite bounds for their first positive Steklov eigenvalues.
We describe the meshes, compute the geometric transfer coefficients,
and establish the CR threshold on the level-five mesh. The energy $E_{G_2}$ and the boundary moments $N_{G_2},m_{G_2}$
in~\eqref{eq:trialquantities} determine the centered Rayleigh quotient
in~\eqref{eq:G2upper}.

\subsection{The polygons and their uniform midpoint refinements}
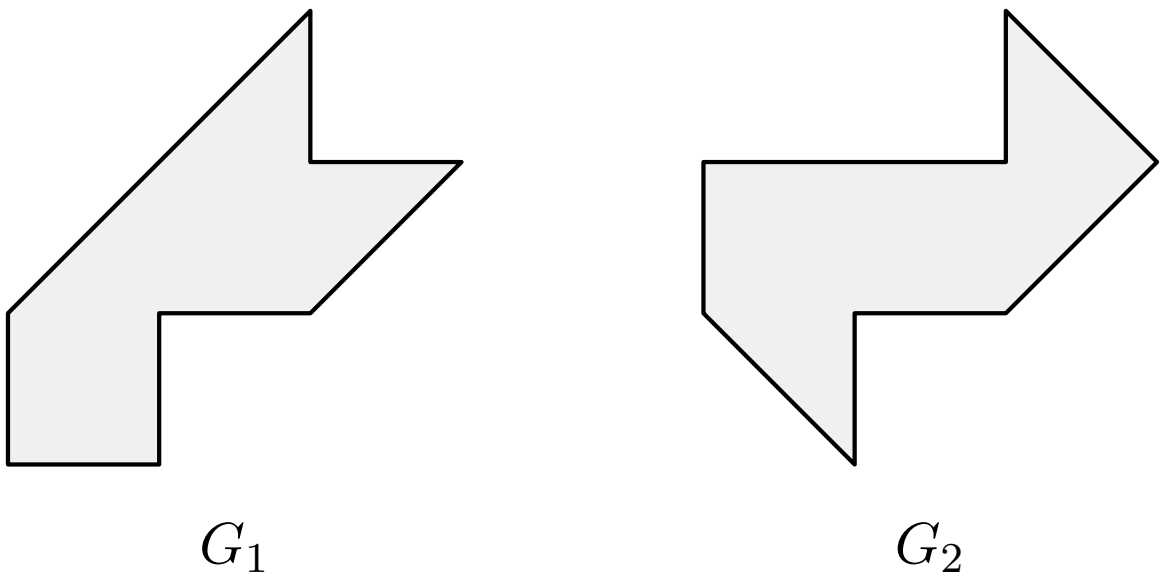
\begin{figure}[t]
\centering
\begin{tikzpicture}[x=.50cm,y=.50cm,line join=round]
\draw[line width=.8pt,fill=black!6] (-3,-3)--(-3,-1)--(1,3)--(1,1)--(3,1)--(1,-1)--(-1,-1)--(-1,-3)--cycle;
\node at (0,-4.1) {$G_1$};
\begin{scope}[xshift=4.6cm]
\draw[line width=.8pt,fill=black!6] (-3,1)--(1,1)--(1,3)--(3,1)--(1,-1)--(-1,-1)--(-1,-3)--(-3,-1)--cycle;
\node at (0,-4.1) {$G_2$};
\end{scope}
\end{tikzpicture}
\caption{The polygons $G_1$ and $G_2$ in~\eqref{eq:domains}, drawn to the same scale.}
\label{fig:domains}
\end{figure}

The vertices of each polygon, in cyclic order, are
\begin{equation}\label{eq:domains}
\begin{aligned}
G_1:\;&(-3,-3),(-3,-1),(1,3),(1,1),(3,1),(1,-1),(-1,-1),(-1,-3),\\
G_2:\;&(-3,1),(1,1),(1,3),(3,1),(1,-1),(-1,-1),(-1,-3),(-3,-1).
\end{aligned}
\end{equation}
Both have $|G_i|=14$ and $|\partial G_i|=12+6\sqrt2$.
For this ordered pair, Theorem~\ref{thm:main} gives the
separation~\eqref{eq:intro-separation} under the first three
moment identities in~\eqref{eq:trial-data}.
Figure~\ref{fig:domains} illustrates the two domains defined
by the exact vertex coordinates in~\eqref{eq:domains}.

In each domain, write $\mathbf p_i$ for the $i$th vertex in
\eqref{eq:domains}, beginning with index zero. The initial ear
triangulations of $G_1$ and $G_2$ are
\begin{equation}\label{eq:ears}
\begin{aligned}
G_1:\;&(7,0,1),(1,2,3),(1,3,4),(4,5,6),(1,4,6),(1,6,7),\\
G_2:\;&(7,0,1),(1,2,3),(7,1,3),(3,4,5),(7,3,5),(5,6,7).
\end{aligned}
\end{equation}
In each polygon, the six triangles in~\eqref{eq:ears} have negative
orientation, disjoint interiors and total area $14$. The diagonals of
each triangulation lie in its polygon.
At each refinement level $k\ge1$, use $m_{ab}$ for the shared
vertex index of the midpoint on the edge with endpoint indices
$a,b$; thus
\begin{equation}\label{eq:midpoint-coordinates}
 \mathbf p_{m_{ab}}=\tfrac12(\mathbf p_a+\mathbf p_b).
\end{equation}
Replace every oriented triangle with vertex indices $(a,b,c)$ by
\begin{equation}\label{eq:red}
 (a,m_{ab},m_{ca}),\quad(m_{ab},b,m_{bc}),\quad
 (m_{ca},m_{bc},c),\quad(m_{ab},m_{bc},m_{ca}).
\end{equation}
The shared indices make each mesh conforming;~\eqref{eq:midpoint-coordinates}
preserves rational vertex coordinates.
On $G_1$ the level-$k$ triangulation contains $6\,4^k$ triangles
and $8\,2^k$ physical boundary edges. Appendix~\ref{app:trial}
specifies the numbering of the new midpoints and degrees of freedom.

\subsection{Identification and common scale}
\label{sec:source}
The polygon coordinates in~\cite[Example~4.1]{Nigam2025} use a
common drawing scale and a separate translation for each polygon.
Removing the scale and translations from the figure source of the
cited preprint gives the vertex lists
\begin{equation}\label{eq:sourcepaths}
\begin{aligned}
P_A:\;&(0,0),(1,0),(3/2,1/2),(2,0),
          (2,1),(3/2,3/2),(1/2,1/2),(0,1),\\
P_B:\;&(0,0),(1/2,-1/2),(1,0),(1/2,1/2),
          (1,1),(1,2),(1/2,3/2),(0,2).
\end{aligned}
\end{equation}
The subscripts $A$ and $B$ follow the lettering in the figure source.

\begin{proposition}\label{prop:similarity}
The affine maps
\begin{equation}\label{eq:similaritymaps}
 \begin{aligned}
 T_A(x,y)&=\left(1-\frac{x+y}{4},\frac12+\frac{y-x}{4}\right),\\
 T_B(x,y)&=\left(\frac12+\frac{x-y}{4},1+\frac{x+y}{4}\right)
 \end{aligned}
\end{equation}
satisfy $T_A(G_2)=P_A$ and $T_B(G_1)=P_B$.
Both are similarities with length ratio $s=1/(2\sqrt2)$.
With $\sigma_1$ defined in~\eqref{eq:minmax},
\begin{equation}\label{eq:stecl-scaling}
 \sigma_1(T_A(G_2))=2\sqrt2\,\sigma_1(G_2),
 \qquad
 \sigma_1(T_B(G_1))=2\sqrt2\,\sigma_1(G_1).
\end{equation}
\end{proposition}
\begin{proof}
Number the vertices of $P_A$ and $P_B$ in~\eqref{eq:sourcepaths}
from zero. In the order~\eqref{eq:domains}, $T_A$ sends the vertices
of $G_2$ to vertices $5,6,7,0,1,2,3,4$ of $P_A$,
and $T_B$ sends the vertices of $G_1$ to vertices
$1,0,7,6,5,4,3,2$ of $P_B$.
Thus the maps identify the polygon boundaries and bounded interiors.
The linear parts satisfy
\[
 \mathsf M_A=\tfrac14\begin{pmatrix}-1&-1\\-1&1\end{pmatrix},\quad
 \mathsf M_B=\tfrac14\begin{pmatrix}1&-1\\1&1\end{pmatrix},\quad
 \mathsf M_A^T\mathsf M_A=\mathsf M_B^T\mathsf M_B=I_2/8.
\]
For a similarity $T(x)=sOx+\mathbf b_0$, with $s>0$,
$O\in\R^{2\times2}$ orthogonal and $\mathbf b_0\in\R^2$, and
$v(Tx)=u(x)$, change of variables gives
\[
 a_{TP}(v,v)=a_P(u,u),\qquad
 b_{TP}(v,v)=s\,b_P(u,u),\qquad
 \int_{\partial(TP)}v=s\int_{\partial P}u.
\]
Hence the mean-zero condition is preserved and every admissible
Rayleigh quotient is multiplied by $s^{-1}=2\sqrt2$.
Taking the infimum proves~\eqref{eq:stecl-scaling}.
\end{proof}

\subsection{Exact boundary coefficients}
The geometric coefficients are determined by six types of physical
boundary edge. Each corner cell with two such edges contributes
both edge terms.
\begin{proposition}
\label{prop:geometry}
Let $\mathcal T_k$ be the level-$k$ red refinement of the $G_1$
triangulation in~\eqref{eq:ears}.  Write $c_k$, $d_k$, $\gamma_k$ and $\eta_k$ for
$c_h$, $d_h$, $\gamma_h$ and $\eta_h$ of~\eqref{eq:localconstants},
\eqref{eq:gamma-local} and~\eqref{eq:angle-coefficient}, respectively,
when $\mathcal T_h=\mathcal T_k$.  For $k\in\{2,3,5\}$,
the coefficients are
\begin{equation}\label{eq:exactgeometry}
 c_k=2^{5-k}\frac{15+6\sqrt2+3\sqrt5}{64},
 \qquad
 d_k=2^{5-k}\frac{1+16\sqrt2}{192}.
\end{equation}
The locally coupled coefficient has the exact value
\begin{equation}\label{eq:exact-gamma}
 \gamma_k=2^{5-k}\gamma_5,\qquad
 \gamma_5=\sqrt{\frac{3+\sqrt5}{192}}
             +\sqrt{\frac{13+3\sqrt{17}}{24576}}.
\end{equation}
The angle-aware constant is
\begin{equation}\label{eq:exact-eta}
 \begin{aligned}
 \eta_k&=2^{5-k}\eta_5,\qquad \eta_5=\sqrt{A_\star+B_\star+\sqrt{2A_\star B_\star}},\\
 A_\star&=\frac{3+\sqrt5}{192},\qquad
 B_\star=\frac{13+3\sqrt{17}}{24576}.
 \end{aligned}
\end{equation}
At every level exactly three triangles have two physical boundary
edges.  At levels $k=2,3,5$, respectively, the numbers of triangles
with one physical boundary edge are $26,58,250$.
\end{proposition}

\begin{proof}
Write $\operatorname{tr}$ for the matrix trace.  For a specified edge put
$\zeta_{K,e}=\operatorname{tr}(\mathsf M_{K,e}^T\mathsf M_{K,e})/|K|$.
The positive eigenvalues of $\mathsf M_{K,e}^T\mathsf M_{K,e}$
have product $|K|^2$; their sum is $|K|\zeta_{K,e}$.
Thus $\zeta_{K,e}\ge2$ and their larger value is
$|K|(\zeta_{K,e}+\sqrt{\zeta_{K,e}^2-4})/2$.
Substitution into~\eqref{eq:Mdef} gives
\begin{equation}\label{eq:edgeformula}
 \vartheta_{K,e}=\frac{|e|}{4}
 \bigl(\zeta_{K,e}+\sqrt{\zeta_{K,e}^2-4}\bigr).
\end{equation}
Substituting the ears~\eqref{eq:ears} into~\eqref{eq:Mdef} yields
Table~\ref{tab:types}, stated in level-five units.  The original
boundary sides of types I--VI are respectively
$(7,0),(0,1),(6,7)$; $(1,2)$; $(2,3)$; $(3,4)$; $(4,5)$; $(5,6)$.

Two direct calculations fix the normalization of these edge types.
A level-five type-I triangle next to the original side $(0,1)$
has vertices
$(-3,-47/16)$, $(-3,-23/8)$ and $(-47/16,-47/16)$.
For the physical edge joining the first two vertices,
\[
 |K|=1/512,\qquad |e|=1/16,\qquad
 \mathsf M_{K,e}=\frac1{32}
 \begin{pmatrix}-2&0\\1&1\end{pmatrix},\qquad
 \zeta_{K,e}=3.
\]
The two-edge descendant of the ear $(4,5,6)$ at $(1,-1)$
has vertices $(1,-1)$, $(17/16,-15/16)$ and $(15/16,-1)$.
Its area is $1/512$.  Orienting its two physical edges away
from $(1,-1)$ gives the matrices
\[
 \mathsf M_{\rm V}=\frac1{32}
       \begin{pmatrix}3&1\\1&1\end{pmatrix},\qquad
 \mathsf M_{\rm VI}=\frac1{32}
       \begin{pmatrix}-3&-1\\-2&0\end{pmatrix}.
\]
The type-V and type-VI edges have lengths $\sqrt2/16$ and $1/16$
and shape parameters $\zeta_{K,e}=6$ and $7$, respectively.  The contribution of this triangle is the sum of the two
edge contributions from~\eqref{eq:edgeformula}.

The only ears with two physical sides have pairs I+I, II+III and
V+VI.  Red refinement leaves one double-edge descendant at each
of their common vertices.  Every other boundary cell has one side,
so their number is $8\,2^k-6$.
\begin{table}[t]
\centering\small
\caption{The six specified-edge types on the level-five $G_1$
mesh.  The multiplicity is the number of physical edges of each type.}
\label{tab:types}
\begin{tabular}{@{}c r r r l l@{}}
\toprule
Type &$\zeta_{K,e}$&$|e|^2$&Count&$\vartheta_{K,e}$
                         &$|e|^3/(12|K|)$\\\midrule
I   &$3$    &$1/256$ &$96$&$(3+\sqrt5)/64$ &$1/96$\\
II  &$3$    &$1/32$  &$32$&$(3\sqrt2+\sqrt{10})/32$ &$\sqrt2/12$\\
III &$13/2$ &$1/256$ &$32$&$(13+3\sqrt{17})/128$ &$1/192$\\
IV  &$15$   &$1/256$ &$32$&$(15+\sqrt{221})/64$ &$1/96$\\
V   &$6$    &$1/128$ &$32$&$(4+3\sqrt2)/32$ &$\sqrt2/48$\\
VI  &$7$    &$1/256$ &$32$&$(7+3\sqrt5)/64$ &$1/96$\\
\bottomrule
\end{tabular}
\end{table}
For $c_5$, every single contribution and the I+I and II+III
sums are less than $15/32$.  This follows by positive squaring
from $\sqrt2<3/2$, $\sqrt5<9/4$, $\sqrt{10}<13/4$,
$\sqrt{17}<5$, and $\sqrt{221}<15$.  The V+VI sum equals
$(15+6\sqrt2+3\sqrt5)/64>15/32$, using
$\sqrt2>7/5$ and $\sqrt5>11/5$.
For $d_5$, the II+III sum is $(1+16\sqrt2)/192$;
it exceeds each single contribution and the other two sums
$1/48$ and $(1+2\sqrt2)/96$.  These comparisons establish
\eqref{eq:exactgeometry} at $k=5$.

Write $\omega_{\rm I},\ldots,\omega_{\rm VI}$ for the square
roots of the products of the last two columns of Table~\ref{tab:types}.
Their exact
squares give the rational bounds
\[
 \begin{gathered}
 \omega_{\rm I}<.03,\quad .16<\omega_{\rm II}<.166,\quad
 \omega_{\rm III}<.033,\\
 \omega_{\rm IV}<.07,\quad \omega_{\rm V}<.09,\quad
 \omega_{\rm VI}<.05.
 \end{gathered}
\]
Here terminating decimals denote exact rationals; squaring the
positive endpoints verifies each comparison.  Thus the II+III
pair, whose weights are $\sqrt{A_\star},\sqrt{B_\star}$, exceeds every single
weight and the other pair sums (less than $.06$ and $.14$).
The II+III tangents have absolute scalar product $1/\sqrt2$, whereas
I+I and V+VI have products $0$ and $1/\sqrt2$.
Formula~\eqref{eq:twoedge-angular} therefore gives
$\eta_{\rm II+III}=\sqrt{A_\star+B_\star+\sqrt{2A_\star B_\star}}>\sqrt{A_\star}>.16$.
All other angular values are bounded by their scalar sums below
$.14$, except the single II value $\sqrt{A_\star}$, which is also smaller.
The II+III pair therefore attains both $\gamma_5$
in~\eqref{eq:exact-gamma} and $\eta_5$ in~\eqref{eq:exact-eta}.

A child incident to a half of a physical parent edge is an outer
red-refinement triangle, similar to its parent with ratio $1/2$.
The individual specified-edge quantities $\vartheta_{K,e}$,
$\delta_{K,e}$, and $\omega_{K,e}$ therefore scale by $1/2$:
length scales linearly, area quadratically, and
$\|\mathsf M_{K,e}\|_2^2$ quadratically.  A child at a two-edge corner can inherit one or both types of
physical edge. Across the refined mesh the possible contributions
therefore consist of the six single-edge types and the three
corner pairs.  Each corner retains exactly one descendant
with the same pair, while all other boundary descendants have one
physical edge. The maxima for $c_k,d_k,\gamma_k$ and $\eta_k$ thus
scale by $2^{5-k}$ relative to level five, as asserted
in~\eqref{eq:exactgeometry}--\eqref{eq:exact-eta}. Counting the
one-edge and two-edge descendants gives the stated boundary-cell counts.
\end{proof}

\subsection{Interval factorizations of the centered matrix pencils}
\label{subsec:level-five-factorization}
On $\mathcal T_k$, write $W_k^0,V_k^0$ for the spaces
in~\eqref{eq:spaces} and $a_k,b_k$ for the forms in~\eqref{eq:brokenforms}.
Let $\rho_{{\rm dis},k}^2$ denote the supremum defining
$\rho_{\rm dis}^2$ in~\eqref{eq:rhofactors} on this mesh. The parameters
$t_k,\ell_k,\chi_k,\alpha_k$ enter the pencils in~\eqref{eq:threematrices}.
Write $L_k$ and $\mathsf H_k$ for the formulas
in~\eqref{eq:transfer-matrix} on this mesh. We suppress the
level index on the assembled matrices.

Table~\ref{tab:certparams} lists the matrix dimensions, the Cholesky
factorization parameters and the pivot bounds. The interval arithmetic
is given in Appendix~\ref{app:repro}.

\begin{table}[t]
\centering\small
\caption{Parameters and pivot data for the centered pencils.
The middle panel gives the positive pivot counts from interval
Cholesky factorization. The last panel gives the reported strict
lower bounds on the Schur-pivot intervals. Dashes mark computations
omitted at level five.}
\label{tab:certparams}
\begin{tabular}{@{}c c c c c c@{}}
\toprule
$k$&$t_k$&$\ell_k$&$\chi_k$&$\alpha_k$& \shortstack{Dyadic\\bits}\\\midrule
2&$951711/10^7$&$289461/2500000$&$3014563/10^6$&$10^4$&256\\
3&$128089/1250000$&$225311/2000000$&$594333/400000$&$10^5$&320\\
5&$53/500$&--&--&--&256\\
\bottomrule
\end{tabular}
\par\smallskip
\begin{tabular}{@{}c r r r l@{}}
\toprule
$k$&Cells&$\dim W_k^0$&$\dim V_k^0$&\shortstack{Positive pivots\\CR/$P_1$/complement}\\\midrule
2&96&159&64&$159/64/159$\\
3&384&607&224&$607/224/607$\\
5&6144&9343&--&$9343/--/--$\\
\bottomrule
\end{tabular}
\par\smallskip
\begin{tabular}{@{}c c c c@{}}
\toprule
$k$&CR&$P_1$&Complement\\\midrule
2&$2^{-10}$&$2^{-14}$&$2^{-4}$\\
3&$2^{-9}$&$2^{-13}$&$2^{-3}$\\
5&$2^{-3}$&--&--\\
\bottomrule
\end{tabular}
\end{table}

The centered pencils are assembled over $\Q(\sqrt2)$ using
\eqref{eq:localstiff}--\eqref{eq:fulltrace},
\eqref{eq:centered}, \eqref{eq:grounded}, and
\eqref{eq:JandC}--\eqref{eq:conforming-matrices}.
The conforming forms can also be assembled directly on the
nodal basis. Interval Cholesky updates use the square-root
variant of Lemma~\ref{lem:interval}, with the precision in
Table~\ref{tab:certparams}. For levels two and three, fixed
elimination permutations are used for each pencil. At level five,
a recursive geometric separator ordering is used, with the
nonzero boundary-mean coordinates (except the grounded coordinate)
placed last. A second computation factors the level-five CR pencil by interval
$LDL^T$ elimination. The counts refer to the centered matrices.

For the seven centered Cholesky tests, let $n_{k,\nu}$ be the
corresponding matrix dimension and $r_{k,\nu}$ the last-panel
bound in Table~\ref{tab:certparams}, where
$\nu\in\{\mathrm{CR},\mathrm C,\mathrm{comp}\}$.
The reported bound for each pivot interval is
\begin{equation}\label{eq:certified-pivots}
 \inf\mathcal D_{k,\nu,j}>r_{k,\nu}>0,\qquad
 j=0,\ldots,n_{k,\nu}-1.
\end{equation}
The seven Cholesky factorizations have $11163$ pivots in total.
The additional level-five $LDL^T$ factorization has $9343$.

\begin{proposition}
\label{prop:thresholds}
For the $G_1$ meshes~\eqref{eq:ears}--\eqref{eq:red} and
parameters in Table~\ref{tab:certparams}, assume that the
pivot bounds~\eqref{eq:certified-pivots} hold for
interval factorizations satisfying the hypotheses of
Lemma~\ref{lem:interval}. Then all three exact pencils
in~\eqref{eq:threematrices} at levels two and three, and the CR
pencil at level five, are strictly positive definite. Consequently
\begin{equation}\label{eq:exact-threshold-results}
 \begin{aligned}
 a_k(w,w)&\ge t_k b_k(w,w) &&(w\in W_k^0),\quad k=2,3,5,\\
 a_{G_1}(v,v)&\ge\ell_kb_{G_1}(v,v) &&(v\in V_k^0),\quad k=2,3,\\
 \rho_{{\rm dis},k}^2&<\chi_k && k=2,3.
 \end{aligned}
\end{equation}
\end{proposition}
\begin{proof}
Under the stated hypotheses, Lemma~\ref{lem:interval} gives
positive definiteness of each centered pencil.
Lemma~\ref{lem:ground} gives the CR inequality.
Since $\mathsf J$ is a full-rank, form-preserving coordinate
map for $V_h^0$, the same argument with
$\mathsf A_{\rm C},\mathsf Q_{\rm C}$ gives the conforming
inequality. Lemma~\ref{lem:penalty} gives the complement bound.
\end{proof}

On the level-five mesh of $G_1$, put $H=\mathsf A-(53/500)\mathsf Q$.
The $6144$ triangles have $9344$ distinct edges, of which $256$ lie on
$\partial G_1$. We assembled the stiffness matrix, full boundary mass
and boundary mean over $\Q(\sqrt2)$, centered the mass as
in~\eqref{eq:centered}, and removed coordinate $0$ as
in~\eqref{eq:grounded}. The resulting matrix $H$ has order $9343$.
In the geometric separator ordering, we applied the Schur
updates~\eqref{eq:schur-interval} with outward-rounded endpoints
in $2^{-256}\mathbb Z$. The direct $LDL^T$ computation gave
\[
  \min_{0\le j<9343}\inf\mathcal D_j>\frac{9}{40}.
\]
Lemma~\ref{lem:interval} therefore gives $H\succ0$. The discrete
threshold $t_5=53/500$ follows from Lemma~\ref{lem:ground}.

An independent interval factorization of the bordered matrix
in~\eqref{eq:bordered-pencil} gave inertia $(9343,1,0)$. Its scalar
block $-L/t_5$ is negative and its Schur complement is $H$,
so Schur congruence again gives $H\succ0$.

Proposition~\ref{prop:coarse-separation} uses the level-three
CR pencil. The data for levels two and three in Table~\ref{tab:certparams}
also enter the comparison of lower bounds in Section~\ref{subsec:task}.

\subsection{A conforming upper bound for \texorpdfstring{$G_2$}{G2}}
The Rayleigh quotient of a conforming quadratic trial gives an upper
bound from polynomial integrals. On the level-two mesh of $G_2$,
number the $65$ vertices and $160$ edge midpoints in the order
specified in Appendix~\ref{app:nodal-order}. In the resulting quadratic
Lagrange basis $\{\varphi_j\}_{j=1}^{225}$, the trial function is
\begin{equation}\label{eq:trial-vector-definition}
 v_2=10^{-4}\sum_{j=1}^{225}z_j^{(2)}\varphi_j,
 \qquad \mathbf z^{(2)}\in\mathbb Z^{225}.
\end{equation}
Table~\ref{tab:quadratic-trial} gives the coefficients of $\mathbf z^{(2)}$.
For nonnegative integers $r_1,r_2,r_3$, the required barycentric
moments are
\begin{equation}\label{eq:momentformula}
 \begin{aligned}
 \int_K\lambda_{K,1}^{r_1}\lambda_{K,2}^{r_2}\lambda_{K,3}^{r_3}\dd x
 &=\frac{2|K|r_1!r_2!r_3!}{(r_1+r_2+r_3+2)!},\\
 \int_e(\lambda_1^e)^{r_1}(\lambda_2^e)^{r_2}\dd s
 &=\frac{|e|r_1!r_2!}{(r_1+r_2+1)!}.
 \end{aligned}
\end{equation}
Here $\lambda_1^e,\lambda_2^e$ are the one-dimensional affine
coordinates of the endpoints of $e$. Successive beta integrals
on the unit simplex and an affine change of variables give these
formulas. The energy uses moments of degree at most two and the
squared boundary trace uses moments of degree at most four.  Let
\begin{equation}\label{eq:trialquantities}
 \begin{aligned}
 E_{G_2}&=a_{G_2}(v_2,v_2),&
 N_{G_2}&=b_{G_2}(v_2,v_2),\\
 m_{G_2}&=\int_{\partial G_2}v_2\dd s,&
 V_{G_2}&=\mathcal V_{G_2}(v_2)=N_{G_2}-\frac{m_{G_2}^2}{|\partial G_2|}.
 \end{aligned}
\end{equation}
For the quadratic trial $v_2$ in~\eqref{eq:trial-vector-definition},
the reported values of $E_{G_2},N_{G_2},m_{G_2}$ and $V_{G_2}$ are
\begin{equation}\label{eq:trial-data}
\begin{aligned}
 E_{G_2}&=\frac{752544937}{1200000000},\\
 N_{G_2}&=\frac{8684400569}{3000000000}
             +\frac{442428481}{187500000}\sqrt2,\\
 m_{G_2}&=-\frac{3769}{2500}+\frac{5117}{4800}\sqrt2,\\
 V_{G_2}&=\frac{345914095483}{216000000000}
             +\frac{1414433803709}{432000000000}\sqrt2>0.
\end{aligned}
\end{equation}
\begin{proposition}\label{prop:trialverification}
Let $\mathbf z^{(2)}$ be the coefficient vector in
Table~\ref{tab:quadratic-trial}, in the nodal order of
Appendix~\ref{app:nodal-order}, and let $v_2$ be given
by~\eqref{eq:trial-vector-definition}.
Then $v_2\in H^1(G_2)$. If the first three moment
identities in~\eqref{eq:trial-data} hold, the fourth follows
and $V_{G_2}>0$.
\end{proposition}
\begin{proof}
On each triangle, the nodal reconstruction is~\eqref{eq:P2local}.
Adjacent triangles share their three edge nodes, so their quadratic
edge traces agree and $v_2$ is continuous. Expanding its local gradient
in barycentric monomials and applying~\eqref{eq:momentformula}
on the $96$ triangles gives the finite sum used to calculate
the rational energy $E_{G_2}$ in~\eqref{eq:trial-data}. For each of the $32$ physical edges,
write the quadratic trace in its unit arclength parameter
$s\in[0,1]$ as $a_0+a_1s+a_2s^2$. Its exact moments satisfy
\[
 \int_e v_2\dd s=|e|\sum_{i=0}^2\frac{a_i}{i+1},
 \qquad
 \int_e v_2^2\dd s=|e|\sum_{i,j=0}^2\frac{a_ia_j}{i+j+1}.
\]
Summing these formulas over the physical edges in the
mesh gives $m_{G_2}$ and $N_{G_2}$ as elements of $\Q(\sqrt2)$.
Assuming the first three identities in~\eqref{eq:trial-data}, substituting
$|\partial G_2|=12+6\sqrt2$ in
$V_{G_2}=N_{G_2}-m_{G_2}^2/|\partial G_2|$ yields the fourth identity.
Both coefficients of that variance are positive, so $V_{G_2}>0$.
\end{proof}

\begin{proposition}\label{prop:G2upper}
If the first three moment identities in~\eqref{eq:trial-data}
hold, the first positive pure Steklov eigenvalue of the canonical
domain $G_2$ in~\eqref{eq:domains} satisfies
\begin{equation}\label{eq:G2upper}
 \sigma_1(G_2)\le\frac{E_{G_2}}{V_{G_2}}<\frac{100633}{10^6}.
\end{equation}
\end{proposition}
\begin{proof}
Under the first three identities in~\eqref{eq:trial-data},
Proposition~\ref{prop:trialverification} gives $v_2\in H^1(G_2)$
and $V_{G_2}>0$. Subtracting the boundary mean of $v_2$ gives
an admissible function $v_2-m_{G_2}/|\partial G_2|\in V^0(G_2)$ with energy
$E_{G_2}$ and squared boundary norm $V_{G_2}>0$.
The variational formula \eqref{eq:minmax} therefore gives
$\sigma_1(G_2)\le E_{G_2}/V_{G_2}$.
Set $U_{G_2}=100633/10^6$. From~\eqref{eq:trial-data} we obtain
\begin{equation}\label{eq:G2margin}
 U_{G_2}V_{G_2}-E_{G_2}=
 \frac{-201295430978518522+142338716968647797\sqrt2}
      {432000000000000000}>0.
\end{equation}
Let $r_{\sqrt2}=14142135623730950488/10^{19}$.  Direct integer
comparisons give
\begin{equation}\label{eq:sqrt2-lower-check}
 \begin{gathered}
 0<r_{\sqrt2},\qquad r_{\sqrt2}^2<2,\\
 142338716968647797\,r_{\sqrt2}-201295430978518522>0.
 \end{gathered}
\end{equation}
Thus $\sqrt2>r_{\sqrt2}$ and the numerator in~\eqref{eq:G2margin}
is strictly positive. Dividing by $V_{G_2}>0$ gives
$E_{G_2}/V_{G_2}<U_{G_2}$ and proves~\eqref{eq:G2upper}.
\end{proof}

\subsection{A separation criterion at level five}
At the level-five CR threshold established in
Section~\ref{subsec:level-five-factorization}, the scalar bound
$L_{\rm ord}$ in~\eqref{eq:ordinary} exceeds $100633/10^6$.
The angle-aware bound $L_5(\eta_5)$ gives the larger lower endpoint
in~\eqref{eq:main-separation}.

\begin{theorem}
\label{thm:main}
Let $G_1,G_2$ be the connected polygons in~\eqref{eq:domains},
with unit boundary density and the pure harmonic problem
\eqref{eq:weak} on their full boundaries. Assume the first three
trial moment identities in~\eqref{eq:trial-data} hold.
Then their first positive Steklov eigenvalues satisfy
\begin{equation}\label{eq:main-separation}
 \sigma_1(G_2)<\frac{100633}{10^6}
 <\frac{105955}{10^6}<\sigma_1(G_1).
\end{equation}
Consequently the two pure Steklov spectra differ.
\end{theorem}
\begin{proof}
Under the first three identities in~\eqref{eq:trial-data},
\eqref{eq:G2upper} gives the upper bound for $\sigma_1(G_2)$.
Section~\ref{subsec:level-five-factorization} establishes
$\mathsf A-(53/500)\mathsf Q\succ0$ on the level-five mesh of $G_1$.
Lemma~\ref{lem:ground} therefore gives the CR
inequality~\eqref{eq:cr-threshold} at $t_5=53/500$.
Proposition~\ref{prop:geometry} supplies the exact $c_5$
and the angle-aware coefficient $\eta_5$.
We use the strict rational bounds
\begin{equation}\label{eq:angle-rational-majorants}
 c_5<\frac{471774}{10^6},\qquad
 \eta_5<\frac{189228}{10^6}.
\end{equation}
To establish these inequalities using rational comparisons, set
\[
 q_\star=\frac{1414214}{10^6},\qquad
 r_5=\frac{2236068}{10^6},\qquad
 r_{17}=\frac{4123106}{10^6}.
\]
Positive squaring gives $q_\star^2>2$, $r_5^2>5$ and $r_{17}^2>17$.
Consequently~\eqref{eq:exactgeometry} gives
\[
 c_5<\frac{15+6q_\star+3r_5}{64}<\frac{471774}{10^6}.
\]
For the angular coefficient set $u_\star=165140/10^6$ and
$v_\star=321292/10^7$.  With $A_\star,B_\star$ from~\eqref{eq:exact-eta},
\begin{equation}\label{eq:root-majorant-checks}
 \begin{aligned}
 u_\star^2-\frac{3+r_5}{192}
   &=\frac{321}{10^{10}}>0,\\
 v_\star^2-\frac{13+3r_{17}}{24576}
   &=\frac{25442797}{4800000000000000}>0,\\
 (189228/10^6)^2-u_\star^2-v_\star^2-q_\star u_\star v_\star
   &=\frac{10718642823}{62500000000000000}>0.
 \end{aligned}
\end{equation}
Thus $\sqrt{A_\star}<u_\star$ and $\sqrt{B_\star}<v_\star$, and
\[
 \eta_5^2=A_\star+B_\star+\sqrt2\sqrt{A_\star}\sqrt{B_\star}
 <u_\star^2+v_\star^2+q_\star u_\star v_\star<(189228/10^6)^2.
\]
All quantities are positive, so taking square roots proves the
second part of~\eqref{eq:angle-rational-majorants}.

Set $R=10^6/105955$ and introduce the rational comparison matrix
\[
 \mathsf H_\star^{\rm ang}=
 \begin{pmatrix}500/53&189228/10^6\\
                 189228/10^6&471774/10^6\end{pmatrix}.
\]
Let $\mathsf H=\mathsf H_5(\eta_5)$ and
$\overline{\mathsf H}=\mathsf H_\star^{\rm ang}$.
They have nonnegative entries and $\mathsf H_{ij}\le\overline{\mathsf H}_{ij}$.
For $\mathbf x=(x_1,x_2)^T\in\R^2$, set
$\mathbf x_{\rm abs}=(|x_1|,|x_2|)^T$.  Then
\begin{equation}\label{eq:entrywise-comparison}
 \begin{aligned}
 \mathbf x^T\mathsf H\mathbf x
 &\le \mathbf x_{\rm abs}^T\mathsf H\mathbf x_{\rm abs}
 \le \mathbf x_{\rm abs}^T\overline{\mathsf H}\mathbf x_{\rm abs}\\
 &\le\lambda_{\max}(\overline{\mathsf H})\,\mathbf x^T\mathbf x.
 \end{aligned}
\end{equation}
Hence $\lambda_{\max}(\mathsf H)\le\lambda_{\max}(\overline{\mathsf H})$.
The strict rational Sylvester comparisons are
\begin{equation}\label{eq:strong-schur}
 \begin{aligned}
 R-\frac{500}{53}&=\frac{4500}{1123123}>0,\\
 \det(RI_2-\mathsf H_\star^{\rm ang})
 &=\frac{174755516154390243}
       {1487506218312500000000}>\frac1{10^4}.
 \end{aligned}
\end{equation}
Since $RI_2-\mathsf H_\star^{\rm ang}\succ0$,
Theorem~\ref{thm:angle-transfer} and the entrywise
comparison~\eqref{eq:entrywise-comparison} imply
\[
 \sigma_1(G_1)\ge L_5(\eta_5)>
 R^{-1}=\frac{105955}{10^6}.
\]
Together with Proposition~\ref{prop:G2upper}, this yields
\[
 \sigma_1(G_2)<\frac{100633}{10^6}
 <\frac{105955}{10^6}<\sigma_1(G_1),
\]
whose two rational endpoints differ by $5322/10^6$.
Thus the first positive pure Steklov eigenvalues, and hence
the corresponding spectra, are different.
\end{proof}

Under the moment hypotheses of Theorem~\ref{thm:main},
Proposition~\ref{prop:similarity} gives the corresponding
source-scale separation by multiplication of
\eqref{eq:main-separation} by $2\sqrt2$:
\begin{equation}\label{eq:source-separation}
 \sigma_1(P_A)<\frac{100633\sqrt2}{500000}
 <\frac{105955\sqrt2}{500000}<\sigma_1(P_B).
\end{equation}

\subsection{A separation criterion at level three}
The global two-energy coefficient gives a separation criterion
on the coarser level-three mesh.

\begin{proposition}\label{prop:coarse-separation}
For the canonical domains~\eqref{eq:domains}, assume the
level-three CR pencil with $t_3=128089/1250000$ is positive
definite and the first three moment identities in~\eqref{eq:trial-data}
hold. Then
\begin{equation}\label{eq:coarse-separation}
 \sigma_1(G_2)<\frac{100633}{10^6}
 <\frac{101}{1000}\le\sigma_1(G_1).
\end{equation}
\end{proposition}
\begin{proof}
On the $607$-dimensional quotient, the level-three CR pencil is
positive definite by hypothesis. Lemma~\ref{lem:ground} then gives
the CR inequality~\eqref{eq:cr-threshold} at $t_3$.
Rational bounds on the radicals in~\eqref{eq:exactgeometry} give
$c_3<2$ and $d_3<1/2$.
Choose $R=1000/101$ and set
\[
 \mathsf H_3^\star=
  \begin{pmatrix}t_3^{-1}&1\\1&2\end{pmatrix}.
\]
For $c_3<2$ and $\sqrt{c_3d_3}<1$, the relevant
quadratic-form comparison is
\[
 \mathbf s^T\mathsf H_3(\sqrt{c_3d_3})\mathbf s
 \le \mathbf s^T\mathsf H_3^\star\mathbf s
 \quad(\mathbf s=(\sqrt X,\sqrt Y)^T).
\]
The exact rational Sylvester differences are
\begin{equation}\label{eq:coarse-schur}
 R-t_3^{-1}=\frac{1839000}{12936989}>0,
 \qquad
 \det(RI_2-\mathsf H_3^\star)
 =\frac{160886111}{1306635889}>0.
\end{equation}
Since also $R>2$, Sylvester's criterion implies
$RI_2-\mathsf H_3^\star\succ0$. Theorem~\ref{thm:transfer}
with $\beta_3=\sqrt{c_3d_3}$ gives $\sigma_1(G_1)\ge1/R=101/1000$.
The $G_2$ estimate \eqref{eq:G2upper} and the strict rational
middle inequality conclude \eqref{eq:coarse-separation}.
\end{proof}

\subsection{Comparison of lower bounds on the same meshes}\label{subsec:task}
At each level the methods use the same mesh and residual coefficient
$c_k$. The CR formulas share the threshold $t_k$ in
Table~\ref{tab:certparams}. The target is $U=100633/10^6$,
which is a strict upper bound for $\sigma_1(G_2)$ under the hypotheses
of Proposition~\ref{prop:G2upper}. At an admissible threshold $t_k$,
criterion~\eqref{eq:decision} determines whether $L_k(\beta_k)>U$.
This includes the scalar bound $L_{\rm ord}=L_k(\sqrt{c_k/t_k})$
by~\eqref{eq:safe-fallback}. For the conforming bound
in~\eqref{eq:conformingbound}, the matrix inequalities of
Proposition~\ref{prop:thresholds} give separation when
\[
 U(\ell_k^{-1}+c_k+\chi_k)<1.
\]
Table~\ref{tab:task} compares the resulting values of the five formulas.
\begin{table}[t]
\centering\small
\caption{Lower-bound formulas on the meshes of $G_1$. Each value $x$
denotes the reported outward interval $[x,x+10^{-9}]$.
Bold entries exceed the target $U=0.100633$ of
Proposition~\ref{prop:G2upper}.}
\label{tab:task}
\begin{tabular}{@{}lccc@{}}
\toprule
Formula & level 2 & level 3 & level 5\\\midrule
Scalar & $.070020278$ & $.085866890$ & $\mathbf{.100951615}$\\
Global two-energy & $.090742692$ & $\mathbf{.101264532}$ & $\mathbf{.105927316}$\\
Local coupling & $.092090100$ & $\mathbf{.101655370}$ & $\mathbf{.105951257}$\\
Angle-aware & $.092318337$ & $\mathbf{.101719469}$ & $\mathbf{.105955147}$\\
Conforming & $.064827759$ & $.081635686$ & not evaluated\\
\bottomrule
\end{tabular}
\end{table}

All four CR bounds use the discrete threshold
inequality~\eqref{eq:cr-threshold} on $\mathcal T_k$, with different
estimates for the boundary terms. The angular coefficient involves at most
$2^3$ sign choices per triangle. The conforming method uses both
the conforming and complement pencils, of dimensions $(64,159)$
at level two and $(224,607)$ at level three.

Among the levels $k\in\{2,3,5\}$ in Table~\ref{tab:task}, each
two-energy formula first exceeds the target at level three, with a
$607$-dimensional CR pencil. The scalar formula first exceeds it at
level five, with a $9343$-dimensional pencil. At level three the
local and angular refinements increase the lower endpoint obtained
with the global coefficient.
At level two, $t_2<U$ and~\eqref{eq:safe-fallback} gives
$L_2(\beta_2)\le t_2$ for every $\beta_2\ge0$.

\subsection{Common-domain enclosure widths}\label{subsec:widths}
To compare enclosure widths on $G_1$, we use a common upper bound
at each level. Let $g_2$ and $g_3$ be the continuous piecewise affine
trials on the level-two and level-three meshes of $G_1$, with rational
vertex data from Tables~\ref{tab:affine-trial-2} and~\ref{tab:affine-trial-3},
respectively. The energies $a_{G_1}(g_k,g_k)$ and boundary variances
$\mathcal V_{G_1}(g_k)$ are given in~\eqref{eq:G1trial-data}.
For $k=2,3$, define
\begin{equation}\label{eq:G1trialupper}
 U_{G_1,k}:=\frac{a_{G_1}(g_k,g_k)}
 {b_{G_1}(g_k,g_k)-|\partial G_1|^{-1}
       (\int_{\partial G_1}g_k\dd s)^2}.
\end{equation}
The denominator $\mathcal V_{G_1}(g_k)$ in~\eqref{eq:G1trialupper}
is the squared boundary norm after centering $g_k$ as
in~\eqref{eq:boundary-variance}. Under the moment identities
in~\eqref{eq:G1trial-data}, both variances are positive. The variational
formula~\eqref{eq:minmax} and the rational comparisons following
\eqref{eq:G1trial-data} give
\begin{equation}\label{eq:G1-upper}
 \sigma_1(G_1)\le U_{G_1,2}<.115784526,\qquad
 \sigma_1(G_1)\le U_{G_1,3}<.112655620.
\end{equation}
At a fixed level the same quotient~\eqref{eq:G1trialupper}
is used for all five lower formulas in Table~\ref{tab:actual-results}.
Under the matrix inequalities of Proposition~\ref{prop:thresholds}
and the moment identities in~\eqref{eq:G1trial-data},
each difference $U_{G_1,k}-L$ is the width of an enclosure of
$\sigma_1(G_1)$.
\begin{table}[t]
\centering\small
\caption{Bounds and enclosure widths for $\sigma_1(G_1)$ under the matrix
inequalities of Proposition~\ref{prop:thresholds} and the moment identities
in~\eqref{eq:G1trial-data}. The signs in the first column indicate
the direction of outward rounding. All five methods use the same
upper bound at a given level. Widths use the unrounded upper and
lower bounds.}
\label{tab:actual-results}
\begin{tabular}{@{}lrr@{}}
\toprule
Quantity & Level 2 & Level 3\\\midrule
Triangles &96&384\\
Dimensions (CR / conforming / complement)&$159/64/95$&$607/224/383$\\
Angle-aware $L_{\rm ang}>$&$0.092318000$&$0.101719000$\\
Local coupling $L_{\rm loc}>$ & $0.092090000$ &$0.101655000$\\
Two-energy $L_{\rm two}>$ & $0.090742692$ &$0.101264532$\\
Ordinary scalar $L_{\rm ord}>$&$0.070020278$ &$0.085866890$\\
Conforming complement $L_{\rm C}>$&$0.064827759$ &$0.081635686$\\
Common $G_1$ upper $U_{G_1,k}<$&$0.115784526$ &$0.112655620$\\
$U_{G_1,k}-L_{\rm ang}<$&$0.023466526$ &$0.010936620$\\
$U_{G_1,k}-L_{\rm loc}<$&$0.023694526$ &$0.011000620$\\
$U_{G_1,k}-L_{\rm two}<$&$0.025041833$ &$0.011391087$\\
$U_{G_1,k}-L_{\rm ord}<$&$0.045764248$ &$0.026788729$\\
$U_{G_1,k}-L_{\rm C}<$&$0.050956767$ &$0.031019933$\\
\bottomrule
\end{tabular}
\end{table}
Each width in Table~\ref{tab:actual-results} comes from outward
evaluation of $U_{G_1,k}-L$. Appendix~\ref{app:width-tests} gives
rational Sylvester inequalities for the angular and local bounds.

\section{Conclusions}\label{sec:conclusion}
For a polygon with a conforming triangulation, the energy
decomposition~\eqref{eq:energy-split} for the CR interpolant $I_hu$
and its residual $e_h=u-I_hu$ reduces the lower bound for the first
positive Steklov eigenvalue to the two-dimensional eigenvalue problem
in~\eqref{eq:transfer-matrix}. The zero edge means of $e_h$ allow the
two trace estimates to be paired on each physical edge
in~\eqref{eq:local-cross-edge}. Retaining the angles between boundary
edges of the same triangle gives the coefficient $\eta_h$
in~\eqref{eq:angle-coefficient}. At a fixed discrete threshold, the
global, local and angle-aware estimates give the ordered lower bounds
in~\eqref{eq:angle-bound}. Proposition~\ref{prop:angle-gain}
quantifies the improvement from the edge directions.

For the Gordon--Webb--Wolpert polygons, the centered Rayleigh quotient
of the quadratic trial $v_2$ gives $\sigma_1(G_2)<0.100633$
in~\eqref{eq:G2upper} under the first three moment identities
in~\eqref{eq:trial-data}. If the level-three CR pencil on $G_1$ is
positive definite at $t_3=128089/1250000$, the global two-energy
estimate gives $\sigma_1(G_1)\ge0.101$ in~\eqref{eq:coarse-separation}.
At the same threshold the scalar bound in Table~\ref{tab:task} is
below $0.100633$. Section~\ref{subsec:level-five-factorization}
establishes the level-five CR threshold $t_5=53/500$. The angle-aware
estimate then gives $\sigma_1(G_1)>0.105955$. Under the three moment
identities, the resulting separation of $\sigma_1(G_1)$ and
$\sigma_1(G_2)$ is~\eqref{eq:main-separation}.

\section*{Code availability}
The authors will make the code used for the computations in this paper
publicly available.

\appendix
\section{Exact trial functions and polynomial integrals}
\label{app:trial}
We give the nodal order and coefficients of three conforming trial
functions. On $G_2$, the quadratic trial $v_2$ defined
in~\eqref{eq:trial-vector-definition} gives the centered Rayleigh
quotient $E_{G_2}/V_{G_2}$ in~\eqref{eq:G2upper}. On $G_1$, the
piecewise affine trials $g_2$ and $g_3$ give the quotients
$U_{G_1,2}$ and $U_{G_1,3}$ in~\eqref{eq:G1trialupper}.

\subsection{Mesh and nodal ordering}
\label{app:nodal-order}
Starting from the vertices and oriented ears in
\eqref{eq:domains}--\eqref{eq:ears}, process the triangles
in their current order.  Within each triangle $(a,b,c)$, scan the sides
$(a,b)$, $(b,c)$ and $(c,a)$.  At the first encounter of an
unordered edge, append its midpoint as the next vertex. Use the same
index on every later encounter.  Insert the four children in
the order~\eqref{eq:red}.  This fixes the vertex order after every
red refinement.

After the second refinement of $G_2$, number first its $65$
vertices in this order and then its $160$ edge midpoints, assigning
an edge index at first encounter in the final ordered side scan.
In~\eqref{eq:trial-vector-definition} the coefficients are numbered
from $1$ to $225$, so geometric vertex $i$ corresponds to coefficient
$i+1$. With this ordering, Table~\ref{tab:quadratic-trial} gives
the integer coefficients of the quadratic trial $v_2$ in
Proposition~\ref{prop:trialverification}.

On each triangle $K$, denote the values of $v_2$ at vertex $i$ and at
the midpoint of the edge joining vertices $i,j$ by $v_{K,i}^{(2)}$ and
$v_{K,ij}^{(2)}$, respectively.
With the local barycentric coordinates $\lambda_{K,1},\lambda_{K,2},\lambda_{K,3}$,
\begin{equation}\label{eq:P2local}
 v_2|_K=\sum_{i=1}^{3}v_{K,i}^{(2)}\lambda_{K,i}(2\lambda_{K,i}-1)
       +\sum_{1\le i<j\le3}4v_{K,ij}^{(2)}\lambda_{K,i}\lambda_{K,j}.
\end{equation}
Adjacent triangles have the same three values on a common edge.
Their quadratic traces therefore agree, so $v_2$ is continuous and
belongs to $H^1(G_2)$. On each triangle its gradient has degree at most
one, and on each physical edge its squared trace has degree at most
four. For the moments in~\eqref{eq:trial-data}, applying
\eqref{eq:momentformula} to~\eqref{eq:P2local} expresses $E_{G_2}$
as an exact sum over triangles and $N_{G_2}$ and $m_{G_2}$ as exact
sums over physical edges.

\begingroup
\footnotesize\setlength{\tabcolsep}{2.5pt}
\begin{longtable}{@{}r@{\quad}*{10}{>{$}r<{$}}@{}}
\caption{Integer coefficients $z^{(2)}_{i+j}$ of the quadratic trial $v_2$ on $G_2$. The corresponding nodal value is $10^{-4}z^{(2)}_{i+j}$.}\label{tab:quadratic-trial}\\
\toprule
$i\backslash j$ & 0 & 1 & 2 & 3 & 4 & 5 & 6 & 7 & 8 & 9 \\
\midrule\endfirsthead
\multicolumn{11}{c}{\tablename~\thetable\ (continued)}\\
\toprule
$i\backslash j$ & 0 & 1 & 2 & 3 & 4 & 5 & 6 & 7 & 8 & 9 \\
\midrule\endhead
\bottomrule\endfoot
1 & -4797 & 3894 & 10000 & 6504 & 1593 & -3437 & -8560 & -5134 & -4714 & -2179 \\
11 & -2342 & 7624 & 7052 & 5589 & -10 & 4254 & -362 & 2353 & -4749 & -6533 \\
21 & -6011 & -4918 & -3908 & -4219 & -4659 & -3899 & -3804 & -2164 & 345 & 188 \\
31 & 6276 & 6182 & 5000 & 8812 & 8360 & 7305 & 6304 & 6410 & 6052 & -1256 \\
41 & -3603 & 1643 & 2965 & 4017 & 5676 & 3320 & 4882 & 2700 & 817 & 1885 \\
51 & 924 & -1802 & -217 & -2720 & -4984 & 1243 & -1542 & -4339 & -5404 & -5303 \\
61 & -7543 & -7154 & -6251 & -5351 & -5360 & -5032 & -4633 & -4803 & -4800 & -4396 \\
71 & -4495 & -4038 & -3225 & -3371 & -4664 & -4327 & -4339 & -4703 & -4450 & -4364 \\
81 & -3826 & -3140 & -3087 & -2230 & -1062 & -1145 & -2147 & -1016 & -1016 & 300 \\
91 & 1975 & 1889 & -3832 & -3083 & -3130 & 5307 & 5397 & 4519 & 6984 & 6842 \\
101 & 6174 & 5588 & 5773 & 5322 & 8224 & 8023 & 7449 & 9399 & 9157 & 8588 \\
111 & 7832 & 7642 & 7179 & 5939 & 6091 & 5832 & 6677 & 6637 & 6360 & 6230 \\
121 & 6369 & 6281 & 6761 & 6715 & 6243 & -3935 & -4641 & -1822 & -2962 & -2495 \\
131 & -643 & -1967 & 926 & -529 & 2664 & 3349 & 3928 & 1437 & 3516 & 2055 \\
141 & 4416 & 4833 & 5200 & 5537 & 121 & 2332 & 785 & 6174 & 5278 & 5859 \\
151 & 4998 & 3787 & 4557 & 4110 & 2850 & 3644 & 3453 & 2307 & 3014 & 2065 \\
161 & 1253 & 1715 & 1308 & 259 & 828 & 1607 & 374 & 1069 & 280 & -1053 \\
171 & -331 & -1001 & -2598 & -1734 & 2569 & 1431 & 2106 & -4441 & -5072 & -1390 \\
181 & -3192 & -4191 & -3878 & -4886 & 2631 & 624 & 4462 & 3157 & 1817 & -3484 \\
191 & -2998 & -4575 & 477 & -890 & -2409 & -3953 & -774 & -143 & -2160 & -4603 \\
201 & -4670 & -5994 & -5869 & -5311 & -4813 & -4939 & -7042 & -6869 & -6380 & -8046 \\
211 & -7838 & -7351 & -6702 & -6533 & -6132 & -5038 & -5113 & -5679 & -5620 & -5361 \\
221 & -5167 & -5213 & -5789 & -5733 & -5332 &  &  &  &  &  \\
\end{longtable}
\endgroup

\subsection{Piecewise affine trials on \texorpdfstring{$G_1$}{G1}}
For $k=2,3$, let $\mathbf p^{(k)}_i$ denote vertex $i$ of the level-$k$
mesh of $G_1$. The vertex indices start at zero and follow the order in
Appendix~\ref{app:nodal-order}.
The nodal values in Tables~\ref{tab:affine-trial-2}
and~\ref{tab:affine-trial-3} determine the continuous piecewise
affine functions $g_2$ and $g_3$, respectively.

\begingroup
\footnotesize\setlength{\tabcolsep}{2.5pt}
\begin{longtable}{@{}r@{\quad}*{7}{>{$}r<{$}}@{}}
\caption{Scaled nodal values $10^7g_2(\mathbf p^{(2)}_{i+j})$ on the level-two mesh of $G_1$.}\label{tab:affine-trial-2}\\
\toprule
$i\backslash j$ & 0 & 1 & 2 & 3 & 4 & 5 & 6 \\
\midrule\endfirsthead
\multicolumn{8}{c}{\tablename~\thetable\ (continued)}\\
\toprule
$i\backslash j$ & 0 & 1 & 2 & 3 & 4 & 5 & 6 \\
\midrule\endhead
\bottomrule\endfoot
0 & 0 & -1339030 & -9475430 & -7673331 & -10000000 & -6845763 & -3693217 \\
7 & -255681 & -406170 & -740513 & -1227614 & -5858640 & -8402678 & -4820115 \\
14 & -8828726 & -6006861 & -8355026 & -5593327 & -7256360 & -2442260 & -1275214 \\
21 & -423138 & -753438 & -793208 & -251447 & -338322 & -586760 & -1003832 \\
28 & -1131690 & -1460441 & -3554483 & -5318187 & -3062543 & -7827265 & -8917852 \\
35 & -7296108 & -6815887 & -7971828 & -6381423 & -5404362 & -3672188 & -8240208 \\
42 & -6916877 & -7480578 & -9420152 & -8059054 & -9192844 & -7816827 & -8635346 \\
49 & -7536181 & -6305631 & -7018629 & -6414643 & -4721672 & -5700126 & -4299260 \\
56 & -1900365 & -6628887 & -4970568 & -3014656 & -1805877 & -2204937 & -2093194 \\
63 & -1347308 & -648949 &  &  &  &  &  \\
\end{longtable}
\endgroup

\begingroup
\footnotesize\setlength{\tabcolsep}{2.5pt}
\begin{longtable}{@{}r@{\quad}*{7}{>{$}r<{$}}@{}}
\caption{Scaled nodal values $10^7g_3(\mathbf p^{(3)}_{i+j})$ on the level-three mesh of $G_1$.}\label{tab:affine-trial-3}\\
\toprule
$i\backslash j$ & 0 & 1 & 2 & 3 & 4 & 5 & 6 \\
\midrule\endfirsthead
\multicolumn{8}{c}{\tablename~\thetable\ (continued)}\\
\toprule
$i\backslash j$ & 0 & 1 & 2 & 3 & 4 & 5 & 6 \\
\midrule\endhead
\bottomrule\endfoot
0 & 0 & -1353385 & -9417941 & -7744180 & -10000000 & -7029959 & -3690076 \\
7 & -210438 & -386103 & -742387 & -1193811 & -5956100 & -8382329 & -4884607 \\
14 & -8856151 & -6155486 & -8389689 & -5820186 & -7362894 & -2378996 & -1198782 \\
21 & -388075 & -726711 & -750360 & -244928 & -336655 & -575139 & -988755 \\
28 & -1148509 & -1440628 & -3544300 & -5401513 & -3005661 & -7867755 & -8881532 \\
35 & -7367357 & -6915422 & -7973922 & -6507670 & -5519411 & -3657341 & -8290071 \\
42 & -7034124 & -7570694 & -9428002 & -8110395 & -9194137 & -7879553 & -8647977 \\
49 & -7622753 & -6538760 & -7155124 & -6596769 & -4886407 & -5903762 & -4349479 \\
56 & -1872951 & -6778843 & -5106887 & -2934398 & -1762636 & -2092596 & -2030670 \\
63 & -1293639 & -595040 & -323755 & -546894 & -486280 & -407155 & -539654 \\
70 & -562858 & -757730 & -945569 & -990992 & -330355 & -397883 & -482946 \\
77 & -133866 & -157232 & -288520 & -465099 & -533889 & -660082 & -1099907 \\
84 & -1213771 & -1346299 & -867657 & -952347 & -1079404 & -1283839 & -1303534 \\
91 & -1466818 & -663890 & -773685 & -870763 & -2329595 & -3271170 & -2111211 \\
98 & -4793986 & -5673341 & -4505175 & -4226904 & -5139275 & -3955314 & -6981065 \\
105 & -7611990 & -6712989 & -8658086 & -9147863 & -8401036 & -8154545 & -8624358 \\
112 & -7922266 & -5971738 & -6707063 & -5743107 & -7707429 & -8162530 & -7512141 \\
119 & -7336052 & -7828634 & -7173679 & -6455645 & -7135123 & -6208841 & -3328980 \\
126 & -2409370 & -5201772 & -4285435 & -4619665 & -5837698 & -4959955 & -6769643 \\
133 & -6034112 & -8013172 & -7418016 & -7674221 & -8571786 & -7938813 & -6899959 \\
140 & -7840690 & -7184039 & -8208911 & -9141810 & -8482403 & -8757995 & -9714254 \\
147 & -9035114 & -6323894 & -7301427 & -6612758 & -9598047 & -8917479 & -9313675 \\
154 & -8790582 & -8132727 & -8522952 & -8261715 & -7624793 & -8004025 & -7996751 \\
161 & -7395904 & -7753201 & -7288130 & -6816269 & -7077685 & -6831418 & -6205670 \\
168 & -6544032 & -6979097 & -6268861 & -6683819 & -6213456 & -5381736 & -5838060 \\
175 & -5415365 & -4326635 & -4941300 & -7507635 & -6890803 & -7251883 & -2707169 \\
182 & -1618593 & -5306553 & -3996108 & -3012520 & -3333378 & -2124341 & -7463371 \\
189 & -6470334 & -8379385 & -7736770 & -7077341 & -3678496 & -4057112 & -2644854 \\
196 & -6353543 & -5505317 & -4477258 & -3269202 & -5657592 & -6008790 & -4719905 \\
203 & -1661304 & -2070039 & -1864820 & -1603596 & -1467922 & -2470931 & -2273703 \\
210 & -2733925 & -2644953 & -2105753 & -1599524 & -1654791 & -1261846 & -998823 \\
217 & -1276878 & -867502 & -960299 & -697995 & -376477 & -1908988 & -1637011 \\
224 & -1568942 &  &  &  &  &  &  \\
\end{longtable}
\endgroup

The boundary variance is $\mathcal V_{G_1}(g_k)$ from
\eqref{eq:boundary-variance}.  This is the same centering operation
used for the $G_2$ trial in~\eqref{eq:trialquantities}.
Applying~\eqref{eq:momentformula} to the local gradients and boundary
traces gives sums in $\Q(\sqrt2)$. The computed moment values used in
the enclosure widths are
\begin{equation}\label{eq:G1trial-data}
\begin{aligned}
 a_{G_1}(g_2,g_2)&=\frac{1079683728109}{4000000000000},\\
 \mathcal V_{G_1}(g_2)&=\frac{2905654116631829}{3200000000000000}
   +\frac{3864449761367419}{3840000000000000}\sqrt2,\\
 a_{G_1}(g_3,g_3)&=\frac{13327094602889}{50000000000000},\\
 \mathcal V_{G_1}(g_3)&=\frac{7085700122818847}{7680000000000000}
   +\frac{5225562026488337}{5120000000000000}\sqrt2.
\end{aligned}
\end{equation}
Both variance expressions in~\eqref{eq:G1trial-data} are positive.
To compare the quotients $U_{G_1,2}$ and $U_{G_1,3}$
in~\eqref{eq:G1trialupper} with the endpoints in~\eqref{eq:G1-upper},
use the rational bound
\[
 \sqrt2>\frac{14142135623730950488}{10^{19}},
\]
as verified by the square comparison in~\eqref{eq:sqrt2-lower-check}.
For $k=2,3$, define rational numbers $V_{k,0},V_{k,1}>0$
by the expansion of the trial variance and put
\[
 \begin{aligned}
 \mathcal V_{G_1}(g_k)&=V_{k,0}+V_{k,1}\sqrt2,\\
 \widehat U_2&=115784526/10^9,\qquad
 \widehat U_3=112655620/10^9.
 \end{aligned}
\]
The rational coefficients in~\eqref{eq:G1trial-data} satisfy
\[
 \widehat U_k\left(V_{k,0}+V_{k,1}
       \frac{14142135623730950488}{10^{19}}\right)
       -a_{G_1}(g_k,g_k)>0,\qquad k=2,3.
\]
Thus~\eqref{eq:G1trial-data} implies both bounds in~\eqref{eq:G1-upper}.

\subsection{Rational bounds for the local and angular estimates}
\label{app:width-tests}
The geometry in Proposition~\ref{prop:geometry} gives
\begin{equation}\label{eq:rational-c}
 c_5<471774/10^6,
\end{equation}
and
\begin{equation}\label{eq:rational-gamma}
 \gamma_5<197270/10^6.
\end{equation}
For the bound on $\gamma_5$ in~\eqref{eq:rational-gamma}, use
$\sqrt{A_\star}<165140/10^6$ and $\sqrt{B_\star}<32130/10^6$,
where $A_\star,B_\star$ are defined in~\eqref{eq:exact-eta}. Both
comparisons follow by squaring positive quantities.  For the local formulas set
\[
 R_2^{\rm loc}=10^5/9209,\qquad R_3^{\rm loc}=10^6/101655,
\]
and
\[
 \mathsf H_{k,*}^{\rm loc}=
 \begin{pmatrix}
 t_k^{-1}&2^{5-k}197270/10^6\\
 2^{5-k}197270/10^6&2^{5-k}471774/10^6
 \end{pmatrix}.
\]
Exact fraction arithmetic gives
\begin{equation}\label{eq:local-two-level-determinants}
\begin{aligned}
 \det(R_2^{\rm loc}I_2-\mathsf H_{2,*}^{\rm loc})
 &=\frac{775264919821854961}{12611015542217343750000}>0,\\
 \det(R_3^{\rm loc}I_2-\mathsf H_{3,*}^{\rm loc})
 &=\frac{9322539845468820559}{33090957449330625000000}>0.
\end{aligned}
\end{equation}
Also $R_k^{\rm loc}-t_k^{-1}>0$.  The criterion~\eqref{eq:sylvester}
proves the strict local formula comparisons in
Table~\ref{tab:actual-results}.

For the angular formulas instead set
\[
 R_2^{\rm ang}=10^6/92318,\qquad R_3^{\rm ang}=10^6/101719,
\]
and
\[
 \mathsf H_{k,*}^{\rm ang}=
 \begin{pmatrix}
 t_k^{-1}&2^{5-k}189228/10^6\\
 2^{5-k}189228/10^6&2^{5-k}471774/10^6
 \end{pmatrix}.
\]
The bounds~\eqref{eq:angle-rational-majorants} and the scaling laws in
Proposition~\ref{prop:geometry} bound each entry of $\mathsf H_k(\eta_k)$
by the corresponding entry of $\mathsf H_{k,*}^{\rm ang}$. Direct
rational evaluation gives
\begin{equation}\label{eq:angle-two-level-tests}
 R_k^{\rm ang}-t_k^{-1}>0,\qquad
 \det(R_k^{\rm ang}I_2-\mathsf H_{k,*}^{\rm ang})>10^{-4}
 \quad(k=2,3).
\end{equation}
The inequalities in~\eqref{eq:angle-two-level-tests} and the
criterion~\eqref{eq:angular-sylvester} give the angle-aware lower
endpoints in Table~\ref{tab:actual-results}. Under the matrix
inequalities of Proposition~\ref{prop:thresholds}, the local and
angle-aware endpoints bound $\sigma_1(G_1)$ from below.
The enclosure widths use the exact $G_1$ quotients~\eqref{eq:G1trialupper}
before rounding.

\section{Matrix assembly and outward-rounded arithmetic}
\label{app:repro}
We describe the coordinates and interval operations for the
Schur elimination in Lemma~\ref{lem:interval}.

\subsection{Matrix coordinates and exact field entries}
Use the vertex and triangle order from Appendix~\ref{app:nodal-order}.
For CR coordinates, scan the final triangles $(a,b,c)$ in order
and enumerate their opposite edges $(b,c),(c,a),(a,b)$, assigning
each unordered edge its index at first encounter. This order agrees
with the local basis $1-2\lambda_{K,i}$. To compare CR coordinates
with the side order for the quadratic trial nodes, apply the
permutation that matches the same unordered edge in both lists.
There is one adjacent triangle per physical
edge and two per interior edge.  Assemble the CR stiffness,
full boundary mass and boundary integral using
\eqref{eq:localstiff}--\eqref{eq:fulltrace}.  Center the mass by
\eqref{eq:centered} before grounding the common edge coordinate
in~\eqref{eq:grounded}. The edge and vertex orderings fix the matrices
$\mathsf J$ and $\mathsf C$ in~\eqref{eq:JandC} and the conforming
and complement pencils in~\eqref{eq:threematrices}.

Each exact entry has the form $a+b\sqrt2$ with $a,b\in\Q$.
At precision $p_{\rm bit}$, we enclose the entry in a dyadic interval
$[l/\Lambda,u/\Lambda]$, where $\Lambda=2^{p_{\rm bit}}$ and
$l,u$ are signed integers with $l\le u$.
Let $n_\Lambda=\operatorname{isqrt}(2\Lambda^2)$, where
$\operatorname{isqrt}(N)$ is the greatest nonnegative integer
whose square does not exceed $N$.  Then
\begin{equation}\label{eq:sqrt2enclosure}
 n_\Lambda/\Lambda\le\sqrt2\le(n_\Lambda+1)/\Lambda.
\end{equation}
Multiply this interval by the exact rational $b$, reversing its
endpoints if $b<0$, add $a$, and round the two endpoints outward.
This produces an enclosure of the exact field entry.

\subsection{Arithmetic operations and signed divisors}
For a rational $r$, define
$\operatorname{rd}_-(r)=\lfloor\Lambda r\rfloor/\Lambda$ and
$\operatorname{rd}_+(r)=\lceil\Lambda r\rceil/\Lambda$.
They satisfy $\operatorname{rd}_-(r)\le r\le\operatorname{rd}_+(r)$.
For rational intervals $\mathcal U=[u_-,u_+]$ and
$\mathcal V=[v_-,v_+]$, addition and subtraction are enclosed by
rounding $[u_-+v_-,u_++v_+]$ and $[u_--v_+,u_+-v_-]$ outward.
A product is enclosed by the minimum and maximum of the four
endpoint products, again rounded outward.  If $0\notin\mathcal V$,
the quotient is enclosed by
\begin{equation}\label{eq:interval-division}
 \left[
 \operatorname{rd}_-\!\left(\min_{i,j\in\{-,+\}}u_i/v_j\right),
 \operatorname{rd}_+\!\left(\max_{i,j\in\{-,+\}}u_i/v_j\right)
 \right].
\end{equation}
These endpoint extrema follow from continuity and monotonicity in
one variable at a time on a rectangle.  The rule applies to
numerators of either sign and to negative divisor intervals.

For $r=N/D\ge0$ with integers $N\ge0$, $D>0$, set
$n=\operatorname{isqrt}(\lfloor N\Lambda^2/D\rfloor)$.
Integer squaring implies
$n^2\le N\Lambda^2/D<(n+1)^2$ and hence
\[
 n/\Lambda\le\sqrt r\le(n+1)/\Lambda.
\]
For a nonnegative interval, apply the lower rule at its lower endpoint
and the upper rule at its upper endpoint. Lemma~\ref{lem:interval}
requires a strictly positive lower endpoint whenever a square-root
enclosure is used as a divisor. If outward rounding gives a lower
endpoint of zero, a sharper enclosure is needed before division.

\subsection{Pivot enclosures and spectral bounds}
For the centered pencils of Table~\ref{tab:certparams}, fix a symmetric
elimination permutation and enclose each successive Schur complement
by the updates of Lemma~\ref{lem:interval}. Each update includes every
fill-in entry that can be nonzero. Divisor intervals must exclude zero.
With these enclosures, the signs of the pivots determine the inertia. In particular,
the pencil is positive definite when every pivot interval has a positive
lower endpoint.

Table~\ref{tab:certparams} lists the parameters and pivot bounds
for the centered Cholesky factorizations. For the level-five CR pencil
at $t_5=53/500$, the direct and bordered factorizations in
Section~\ref{subsec:level-five-factorization} both start from exact
entries in $\Q(\sqrt2)$. In both calculations, integer arithmetic
rounds the interval endpoints outward to multiples of $2^{-256}$.
The upper bound on $G_2$ in Theorem~\ref{thm:main} assumes the
first three trial moment identities in~\eqref{eq:trial-data}.
The comparisons on the coarser meshes use the matrix hypotheses in
Propositions~\ref{prop:thresholds} and~\ref{prop:coarse-separation}.

\section{Dirichlet transplantation for the specified polygons}
\label{app:dirichlet}
The right-isosceles pair in Figure~10 of~\cite{GWW1992Invent}
is discussed in Remark~4.9(iv) there.
We give the transplantation on the coordinates
in~\eqref{eq:domains}, using the seven-triangle construction
of~\cite[Sections~2--3, pair~$7_3$]{BCDS1994}.

Use the reference triangle with ordered vertices
$(0,0),(2,0),(0,2)$.  The entries of Table~\ref{tab:dirichlet-tiles}
give the respective images of those vertices under the seven
tile isometries for each domain.
\begin{table}[ht]
\centering\small
\caption{Ordered images of the three reference vertices for the
Dirichlet transplantation.}
\label{tab:dirichlet-tiles}
\begin{tabular}{@{}c ll@{}}
\toprule
Tile & $G_1$ & $G_2$\\\midrule
1 & $((-3,-3),(-3,-1),(-1,-3))$ & $((-1,-1),(-3,-1),(-1,-3))$\\
2 & $((-1,-1),(-3,-1),(-1,-3))$ & $((-1,-1),(-3,-1),(-1,1))$\\
3 & $((-1,-1),(-3,-1),(-1,1))$ & $((-3,1),(-3,-1),(-1,1))$\\
4 & $((-1,-1),(1,-1),(-1,1))$ & $((-1,-1),(1,-1),(-1,1))$\\
5 & $((1,1),(1,-1),(-1,1))$ & $((1,1),(1,-1),(-1,1))$\\
6 & $((1,1),(1,3),(-1,1))$ & $((1,1),(1,-1),(3,1))$\\
7 & $((1,1),(1,-1),(3,1))$ & $((1,1),(1,3),(3,1))$\\
\bottomrule
\end{tabular}
\end{table}
For each domain, adding the oriented boundaries of the positively
oriented tiles cancels the six shared sides and leaves the polygon
boundary, subdividing one side at $(-1,1)$.  Additivity of the
winding number gives coverage one in the polygon and zero outside,
away from the tile sides.  The interiors therefore form a tiling.
On a shared side the two maps agree pointwise, as their images of
the two corresponding reference endpoints agree.

Number the reference vertices from zero.  For the side opposite
vertex $s$, let $\mathsf S_{j,s}$ be the signed permutation matrix
for $G_j$.  Row $i$ is specified by a positive entry $k$ for an
interior side joined to tile $k$, which means that column $k$
contains $1$.  The entry $-i$ specifies an exterior side, with
diagonal coefficient $-1$.  All other row coefficients are zero.
The ordered tuples of row specifications are
\[
\begin{array}{c|cc}
s & \mathsf S_{1,s} & \mathsf S_{2,s}\\\hline
0 &(2,1,-3,5,4,-6,-7)&(-1,3,2,5,4,-6,-7)\\
1 &(-1,-2,4,3,6,5,-7)&(-1,4,-3,2,-5,7,6)\\
2 &(-1,3,2,-4,7,-6,5)&(2,1,-3,-4,6,5,-7).
\end{array}
\]
Set
\[
\mathsf T_{\rm D}=
\begin{pmatrix}
 1&-1&0&0&0&0&-1\\
 -1&0&-1&0&-1&0&0\\
 0&-1&1&-1&0&0&0\\
 1&0&0&-1&0&-1&0\\
 0&1&0&0&-1&1&0\\
 0&0&1&0&0&-1&-1\\
 0&0&0&1&-1&0&1
\end{pmatrix}.
\]
Multiplication gives the intertwining identities
\begin{equation}\label{eq:dirichlet-intertwining}
 \mathsf T_{\rm D}\mathsf S_{1,s}=\mathsf S_{2,s}\mathsf T_{\rm D}
 \qquad(s=0,1,2).
\end{equation}
We also have $\mathsf T_{\rm D}^T\mathsf T_{\rm D}=2I_7+\mathbf z_{\rm D}
\mathbf z_{\rm D}^T$ with $\mathbf z_{\rm D}=(1,-1,1,-1,1,-1,-1)^T$.
In particular $\mathsf T_{\rm D}$ is invertible.

Pull functions back to the reference triangle on each of the
seven tiles and let $\operatorname{tr}_s$ act on the resulting
seven components.  The space $H_0^1(G_j)$ consists precisely of
the vectors of $H^1$ functions satisfying
$\mathsf S_{j,s}\operatorname{tr}_s u=\operatorname{tr}_s u$
on each reference side.  These conditions express matching
interior traces and zero exterior trace.  Matching traces cancel
the internal boundary terms in the distributional gradient.
The identities~\eqref{eq:dirichlet-intertwining} make $\mathsf T_{\rm D}$
a bijection from $H_0^1(G_1)$ to $H_0^1(G_2)$, since its inverse
intertwines in the opposite direction. Each $\mathsf S_{j,s}$ is
symmetric, so transposing~\eqref{eq:dirichlet-intertwining} shows that
$\mathsf T_{\rm D}^T$ takes admissible test functions on $G_2$
to admissible test functions on $G_1$.

The tile maps are isometries.  In the pullback coordinates,
the sum of tile energy pairings and the sum of tile $L^2$ pairings
give, respectively,
\[
 a_{G_2}(\mathsf T_{\rm D}u,v)=a_{G_1}(u,\mathsf T_{\rm D}^T v),
 \qquad
 \int_{G_2}(\mathsf T_{\rm D}u)v\,\dd x
   =\int_{G_1}u(\mathsf T_{\rm D}^T v)\,\dd x.
\]
Applying the weak Dirichlet eigenvalue equation on $G_1$ with
test function $\mathsf T_{\rm D}^T v$ proves the equation on $G_2$
for $\mathsf T_{\rm D}u$ at the same eigenvalue. Applying the inverse
$\mathsf T_{\rm D}^{-1}$ gives the converse. Thus $\mathsf T_{\rm D}$
identifies the two Dirichlet eigenspaces at each eigenvalue and
preserves its multiplicity.  The longest straight boundary sides of
$G_1$ and $G_2$ have lengths $4\sqrt2$ and $4$, respectively,
so the polygons are noncongruent.


\begin{thebibliography}{99}
\bibitem{BCDS1994}
P. Buser, J. Conway, P. Doyle, and K.-D. Semmler,
\emph{Some planar isospectral domains}, Internat. Math. Res.
Notices, 1994, no.~9, pp.~391--400.

\bibitem{CS2026}
C. Carstensen and T. Stiebert, \emph{Galerkin error reduction and
eigenvalue localisation for conforming FEM},
Numerische Mathematik (2026).

\bibitem{CZ2026}
Z. Cheng and Y. Zhang, \emph{The polygonal Weinstock inequality
and quantitative stability}, arXiv:2611.32028v2 (2026).

\bibitem{CR1973}
M. Crouzeix and P.-A. Raviart, \emph{Conforming and nonconforming
finite element methods for solving the stationary Stokes equations I},
Rev. Fran\c{c}aise Automat. Inform. Rech. Op\'er. Anal. Num\'er.,
7 (1973), no.~R3, pp.~33--75.

\bibitem{DGMRV2026}
E. B. Dryden, C. Gordon, J. Moreno, J. Rowlett, and
C. Villegas-Blas, \emph{The Steklov spectrum of convex polygonal
domains II: Investigating spectral determination}, J. Geom.
Anal., 36 (2026), article 346.

\bibitem{GP2017}
A. Girouard and I. Polterovich, \emph{Spectral geometry of the
Steklov problem}, J. Spectr. Theory, 7 (2017), pp.~321--359.

\bibitem{GHW2021}
C. Gordon, P. Herbrich, and D. Webb, \emph{Steklov and Robin
isospectral manifolds}, J. Spectr. Theory, 11 (2021),
pp.~39--61.

\bibitem{GWW1992Invent}
C. Gordon, D. L. Webb, and S. Wolpert, \emph{Isospectral plane
domains and surfaces via Riemannian orbifolds}, Invent. Math.,
110 (1992), pp.~1--22.

\bibitem{GWW1992}
C. Gordon, D. L. Webb, and S. Wolpert, \emph{One cannot hear the
shape of a drum}, Bull. Amer. Math. Soc., 27 (1992), pp.~134--138.

\bibitem{HST2026}
T. Hu, J. Shi, and Q. Tang, \emph{Strictly convex
Steklov-isospectral plane domains}, arXiv:2608.10557 (2026).
\url{https://arxiv.org/abs/2608.10557}.

\bibitem{LLX2013}
Q. Li, Q. Lin, and H. Xie, \emph{Nonconforming finite element
approximations of the Steklov eigenvalue problem and its lower bound
approximations}, Appl. Math., 58 (2013), pp.~129--151.

\bibitem{LXZ2026}
S. Li, H. Xie, and Q. Zhai, \emph{Asymptotic lower bounds of
eigenvalues for the Steklov eigenvalue problem}, Commun. Appl.
Math. Comput. (2026), online publication.

\bibitem{LP2025}
X. Liu and M. Plum, \emph{A Two-Stage Finite Element
Approach for High-precision Guaranteed Lower Eigenvalue Bounds},
arXiv:2512.23182 (2025).

\bibitem{NLYL2020}
T. Nakano, Q. Li, M. Yue, and X. Liu, \emph{Guaranteed
lower eigenvalue bounds for Steklov operators using conforming
finite element methods}, Comput. Methods Appl. Math., 24 (2024),
pp.~495--510.

\bibitem{NR2015}
A. I. Nazarov and S. I. Repin, \emph{Exact constants in Poincar\'e
type inequalities for functions with zero mean boundary traces},
Math. Methods Appl. Sci., 38 (2015), pp.~3195--3207.

\bibitem{Nigam2025}
N. Nigam, \emph{At the intersection of numerical analysis and
spectral geometry}, Proc. ICM 2026, vol.~7, SIAM (2026), pp.~90--109.

Polygon coordinates in the preprint arXiv:2512.25012v1 (2025).
\url{https://arxiv.org/abs/2512.25012v1}.

\bibitem{Tran2026}
N. T. Tran, \emph{Lower eigenvalue bounds with hybrid high-order
methods}, IMA J. Numer. Anal. (2026), article draf148.

\bibitem{YXL2019}
C. You, H. Xie, and X. Liu, \emph{Guaranteed eigenvalue bounds
for the Steklov eigenvalue problem},
SIAM J. Numer. Anal., 57 (2019), pp.~1395--1410.

\end{thebibliography}
\end{document}